\documentclass[11pt, reqno, a4paper]{amsart}

\usepackage{iftex}

\ifPDFTeX
  \usepackage[T1]{fontenc}
  \usepackage{lmodern}
  \usepackage{xcolor}
  \usepackage{hyperref}
\else
  \usepackage[T1]{fontenc}
  \usepackage{lmodern}
  \usepackage[dvipdfmx]{xcolor}
  \usepackage[dvipdfmx]{hyperref}
\fi

\definecolor{darkblue}{rgb}{0.0, 0.0, 0.55}
\definecolor{darkmagenta}{rgb}{0.55, 0.0, 0.55}
\definecolor{darkcyan}{rgb}{0.0, 0.55, 0.55}

\hypersetup{
  colorlinks = true,
  linkcolor  = darkblue,
  citecolor  = darkmagenta,
  urlcolor   = darkcyan
}

\usepackage{amssymb, amsthm}
\usepackage{mathtools}
\usepackage{mathrsfs}
\usepackage{nccmath}

\usepackage[all]{xy}

\usepackage[
  left=2.5cm,
  right=2.5cm,
  top=2.5cm,
  bottom=2.5cm,
]{geometry}

\usepackage{enumitem}
\setlist[enumerate]{
  label=\textup{(\arabic*)},
  font=\normalfont,
}
\setlist[itemize]{
  font=\normalfont,
}

\theoremstyle{plain} 
\newtheorem{thm}{Theorem}[section]
\newtheorem{cor}[thm]{Corollary}
\newtheorem{lem}[thm]{Lemma}
\newtheorem{prop}[thm]{Proposition}

\theoremstyle{definition}
\newtheorem{dfn}[thm]{Definition}
\newtheorem{ex}[thm]{Example}

\newtheorem{rem}[thm]{Remark}

\numberwithin{equation}{section}

\renewcommand{\mod}{\operatorname{\mathsf{mod}}}
\newcommand{\GrMod}{\operatorname{\mathsf{GrMod}}}
\newcommand{\grmod}{\operatorname{\mathsf{grmod}}}
\newcommand{\Tors}{\operatorname{\mathsf{Tors}}}
\newcommand{\tors}{\operatorname{\mathsf{tors}}}
\newcommand{\QGr}{\operatorname{\mathsf{QGr}}}
\newcommand{\qgr}{\operatorname{\mathsf{qgr}}}
\newcommand{\D}{\operatorname{\mathsf{D}}}
\newcommand{\Hom}{\operatorname{Hom}}
\newcommand{\Ext}{\operatorname{Ext}}

\newcommand{\GrAut}{\operatorname{GrAut}}
\renewcommand{\Im}{\operatorname{Im}}
\newcommand{\Ker}{\operatorname{Ker}}
\newcommand{\Coker}{\operatorname{Coker}}
\newcommand{\rk}{\operatorname{rk}}
\newcommand{\projdim}{\operatorname{projdim}}

\newcommand{\gldim}{\operatorname{gldim}}
\newcommand{\GKdim}{\operatorname{GKdim}}
\newcommand{\Proj}{\operatorname{Proj}}

\begin{document}

\title
[Rigidity of noncommutative projective 3-spaces]
{Rigidity of noncommutative projective 3-spaces}

\author{Kenta Ueyama}
\address{Department of Mathematics, Faculty of Science, Shinshu University, 3-1-1 Asahi, Matsumoto, Nagano 390-8621, Japan}
\email{ueyama@shinshu-u.ac.jp}



\begin{abstract}
We show that classifying noncommutative projective $3$-spaces reduces to classifying the graded module categories of their homogeneous coordinate rings. More precisely, let $A$ and $B$ be noetherian Artin-Schelter regular algebras over a field $k$, and suppose that $A$ has global dimension $4$ and Hilbert series $(1-t)^{-4}$. Then $\operatorname{\mathsf{QGr}} A\simeq\operatorname{\mathsf{QGr}} B$ if and only if $\operatorname{\mathsf{GrMod}} A\simeq\operatorname{\mathsf{GrMod}} B$. This holds whether or not $k$-linearity is required. We then extend this rigidity theorem to the case where $A$ has global dimension $d\geq5$, has Hilbert series $(1-t)^{-d}$, and admits a regular normal sequence of $d-4$ elements of degree one.
\end{abstract}

\maketitle

\section{Introduction}
Let $k$ be a field, and let $A$ be a noetherian connected graded $k$-algebra.
We write $\GrMod A$ for the category of graded right $A$-modules and
\[
\QGr A=\GrMod A/\Tors A
\]
for its Serre quotient by the subcategory of torsion modules.
We also write $\qgr A$ for the full subcategory of noetherian objects in $\QGr A$.
When $A$ is commutative and generated in degree one, $\QGr A$ and $\qgr A$ are respectively equivalent to the categories of quasi-coherent and coherent sheaves on $\Proj A$ by Serre's theorem \cite{AZ,Se}.
In this case, Gabriel's reconstruction theorem shows that the scheme $\Proj A$ can be recovered, up to isomorphism, from
the abelian category of (quasi-)coherent sheaves on it \cite{Gab}.
In view of these results, the categories $\QGr A$ and $\qgr A$ themselves are regarded as \emph{noncommutative projective schemes} associated to $A$ \cite{AZ}.
Classifying these categories up to equivalence is a basic problem in noncommutative projective geometry \cite{SvdB}.

Artin-Schelter regular (AS-regular) algebras were introduced as noncommutative analogues of graded polynomial rings \cite{AS} and play a central role in noncommutative projective geometry \cite{Rog1, Rog2}.
When $A$ is AS-regular of dimension $d\geq1$ with Hilbert series $H_A(t)=(1-t)^{-d}$, the categories $\QGr A$ and $\qgr A$ are regarded as \emph{noncommutative projective $(d-1)$-spaces}.

In order to understand noncommutative projective spaces, much work has been devoted to the classification of AS-regular algebras.
The classification of AS-regular algebras of dimension at most two is straightforward.
In dimension three, a geometric classification of AS-regular algebras generated in degree one was given by Artin, Tate, and Van den Bergh \cite{ATV1}.
In the quadratic case, explicit defining relations and a classification of the categories $\GrMod A$ up to $k$-linear equivalence are given in \cite{IM,Mat}.
In dimension four, many families and partial classification results are known
\cite{CV,Ing,LBSV,LPWZ,Pym,RZ,SS,VVR,ZZ}.
However, the general classification problem remains open in dimensions
four and higher.

Noncommutative projective spaces are connected with several areas of mathematics through their derived categories.
For example, these categories are closely related to Koszul duality \cite{JBGG,MoRR} and higher Auslander-Reiten theory \cite{HIO,MM}.
They are also used to study noncommutative deformations of algebraic varieties \cite{AOU,AOU2}.

For noetherian connected graded algebras $A$ and $B$, the implication
\[
\GrMod A\simeq\GrMod B
\quad\Longrightarrow\quad
\QGr A\simeq\QGr B
\]
holds both for equivalences and for $k$-linear equivalences.
The converse does not hold in general.
In this paper, we study the following rigidity question for noncommutative projective spaces:
if two noncommutative projective spaces $\QGr A$ and $\QGr B$ are equivalent, must $\GrMod A$ and $\GrMod B$ also be equivalent?
An affirmative answer is known for noncommutative projective planes \cite{AOU, SvdB}.
Our main theorem extends this result to noncommutative projective $3$-spaces.

\begin{thm}[{see Theorem~\ref{t:rigidity}}]\label{introthm1}
Let $A$ be a noetherian AS-regular algebra of dimension $4$ with Hilbert series $H_A(t)=(1-t)^{-4}$,
and let $B$ be a noetherian AS-regular algebra.
Then $\QGr A\simeq\QGr B$ if and only if $\GrMod A\simeq\GrMod B$.
This holds whether or not $k$-linearity is required.
\end{thm}

The assumption that $A$ has dimension four is essential to our proof, which does not extend directly to higher dimensions.
We obtain the following extension by assuming that $A$ admits a regular normal sequence of elements of degree one.

\begin{thm}[{see Theorem~\ref{t:ns-rigidity}}]\label{introthm2}
Let $A$ be a noetherian AS-regular algebra of dimension $d\geq5$ with Hilbert series $H_A(t)=(1-t)^{-d}$, and assume that $A$ admits a regular normal sequence $x_1,\ldots,x_{d-4}$ of degree one.
Let $B$ be a noetherian AS-regular algebra.
Then $\QGr A\simeq\QGr B$ if and only if $\GrMod A\simeq\GrMod B$.
This holds whether or not $k$-linearity is required.
\end{thm}

As explained in Remark~\ref{r:tw}, the above theorem
still holds if some Zhang twist of $A$ admits such
a sequence.

We also note that, in Theorems~\ref{introthm1} and~\ref{introthm2},
an equivalence $\QGr A\simeq\QGr B$ forces $B$
to have the same dimension and Hilbert series as $A$;
see Lemma~\ref{l:dim-hilbert}.

For $i\in\mathbb Z$, let $\mathcal O(i)$ denote the image of $A(i)$ in $\qgr A$.
The key step in both proofs is to show that the abelian category $\qgr A$ determines the sequence $(\mathcal O(i))_{i\in\mathbb Z}$ up to shift; see Theorems~\ref{t:intrinsic-O} and~\ref{t:ns-intrinsic-O}.
To prove this when $A$ has dimension four, we introduce an intrinsic Ext-vanishing condition $\eta$.
For torsion-free objects, condition $\eta$ is equivalent
to the finite-dimensionality of the first graded cohomology; see Theorem~\ref{t:eta}.
We show that an object $\mathcal E\in\qgr A$ is isomorphic
to $\mathcal O(i)$ for some $i\in\mathbb Z$
if and only if $\mathcal E$ is rank-one torsion-free, $\mathcal E$ satisfies $\eta$, and $\chi(\mathcal E,\mathcal E)=1$, where $\chi$ is the Euler form; see Theorem~\ref{t:main}.
When $A$ has dimension $d\geq5$ and admits a regular normal sequence of $d-4$ elements of degree one, we also obtain an intrinsic characterization of the objects $\mathcal O(i)$; see Theorem~\ref{t:ns-main}.

Some criteria for $k$-linear equivalences of graded module categories are known \cite{Mori,Sie,Zh}.
Our theorems allow us to apply these criteria to the classification of noncommutative projective spaces up to $k$-linear equivalence.

As an immediate application of our results, we obtain the following corollary for standard graded iterated Ore extensions
$k[x_1][x_2;\sigma_2]\cdots[x_d;\sigma_d]$
of automorphism type, which form a basic class of AS-regular algebras.

\begin{cor}[{see Corollary~\ref{c:ore}}]\label{introcor1}
Let $A=k[x_1][x_2;\sigma_2]\cdots[x_d;\sigma_d]$ be a standard graded iterated Ore extension of automorphism type, and let $B$ be a noetherian AS-regular algebra.
Then $\QGr A$ and $\QGr B$ are $k$-linearly equivalent if and only if $B$ is isomorphic to a Zhang twist of $A$ as a graded $k$-algebra.
\end{cor}

\section{Numerical invariants on noncommutative projective spaces}\label{s:preliminaries}

In this section, we study numerical invariants of objects in $\qgr A$ and their behavior under equivalences.
We will use these invariants to recognize the objects $\mathcal O(i)$ intrinsically.

Throughout, $k$ denotes a field. All algebras are over $k$.
Equivalences of $k$-linear abelian categories are not assumed to be $k$-linear unless explicitly stated.

An algebra is called \emph{noetherian} if it is both left and right noetherian.
For a $k$-vector space $V$, we write $V^*$ for its $k$-dual.
For a graded $k$-vector space $V=\bigoplus_{i\in\mathbb Z}V_i$,
we write $DV$ for its graded $k$-dual, defined by
$(DV)_i=(V_{-i})^*$.
For a graded $k$-vector space $V=\bigoplus_{i\in\mathbb Z}V_i$
such that $\dim_k V_i<\infty$ for every $i\in\mathbb Z$ and
$V_i=0$ for $i\ll0$, we define its \emph{Hilbert series} by
\[
H_V(t):=\sum_{i\in\mathbb Z}(\dim_k V_i)t^i.
\]

\subsection{\texorpdfstring{$\GrMod A$ and $\QGr A$}{GrMod A and QGr A}}

Let $A$ be a connected graded algebra, that is,
$A=\bigoplus_{i\geq 0}A_i$ with $A_0=k$.
We say that $A$ is \emph{locally finite} if $\dim_k A_i<\infty$ for every $i\geq 0$.
Note that every noetherian connected graded algebra is locally finite.

From now on, let $A$ be a noetherian connected graded algebra.
We write $\GrMod A$ for the category of $\mathbb Z$-graded right $A$-modules with degree-zero homomorphisms, and $\grmod A$ for its full subcategory of finitely generated graded modules.
For $M\in\GrMod A$ and $n\in\mathbb Z$, we write $M(n)$ for the \emph{grading shift} defined by $M(n)_i=M_{n+i}$, and $M_{\geq n}=\bigoplus_{i\geq n}M_i$ for the $n$-th \emph{truncation} of $M$.
Note that the rule $M\mapsto M(n)$ defines a $k$-linear
autoequivalence of both $\GrMod A$ and $\grmod A$.
For $M,N\in\GrMod A$, we write
\[
\Hom_A(M,N)
:=\bigoplus_{n\in\mathbb Z}\Hom_{\GrMod A}(M,N(n))
\quad\text{and}\quad
\Ext_A^i(M,N)
:=\bigoplus_{n\in\mathbb Z}\Ext_{\GrMod A}^i(M,N(n)).
\]

Let $\GrAut(A)$ denote the group of graded algebra automorphisms of $A$.
For $M \in \GrMod A$ and $\sigma\in\GrAut(A)$, we define
the graded right $A$-module $M_\sigma$ by setting $M_\sigma:=M$ as a
graded vector space, with right action
$m\cdot a:=m\sigma(a)$.
If $M$ is a graded $A$-bimodule, we keep the left $A$-action unchanged.
Note that $A_\sigma\cong A$ as graded right $A$-modules.

A graded right $A$-module $M\in\GrMod A$ is called \emph{torsion} if, for every
$m\in M$, there exists $n$ such that $mA_{\geq n}=0$.
Let $\Tors A$ denote the full subcategory of $\GrMod A$ consisting of
torsion modules, and set $\tors A=\Tors A\cap\grmod A$.
Since $A$ is noetherian, for $M\in\grmod A$, we have
$M\in\tors A$ if and only if $\dim_k M<\infty$.

Put $\mathfrak m:=A_{\geq 1}$.
The \emph{torsion functor} $\Gamma_{\mathfrak m}:\GrMod A\to\GrMod A$ is defined by
\[
\Gamma_{\mathfrak m}(M)
=\{m\in M\mid mA_{\geq n}=0\text{ for some }n\}
=\varinjlim_n\Hom_A(A/A_{\geq n},M).
\]
Its image is contained in $\Tors A$.
We denote the right derived functors of $\Gamma_{\mathfrak m}$ by
$H_{\mathfrak m}^i$ and call them the \emph{local cohomology functors}.
They are given by
\[
H_{\mathfrak m}^i(M)
=\varinjlim_n\Ext_A^i(A/A_{\geq n},M).
\]

We now define the Serre quotient categories
\[
\QGr A:=\GrMod A/\Tors A,
\qquad
\qgr A:=\grmod A/\tors A,
\]
and denote both quotient functors by $\pi$.
Since $A$ is noetherian, we identify $\qgr A$ with the full subcategory of noetherian objects in $\QGr A$.
We call the categories $\QGr A$ and $\qgr A$ the \emph{noncommutative projective schemes} associated to $A$.

We use calligraphic letters for objects of $\QGr A$ and the corresponding ordinary letters for their graded representatives,
so that $\mathcal M\cong\pi M$.
As an exception, we write $\mathcal O=\pi A$.
Given $\mathcal M\in\qgr A$, we choose $M\in\grmod A$.

Since the grading shift preserves torsion modules, it induces
$k$-linear autoequivalences of $\QGr A$ and $\qgr A$, which we also
denote by $(n)$. Thus $\mathcal O(n)=\pi(A(n))$ for every $n \in\mathbb Z$.

Let $A$ and $B$ be noetherian connected graded algebras.
We write $(\QGr A,\mathcal O_A)\simeq(\QGr B,\mathcal O_B)$
if there is an equivalence $G:\QGr A\to\QGr B$ such that $G(\mathcal O_A)\cong\mathcal O_B$.

It is well known that every equivalence
$F:\GrMod A\to\GrMod B$ induces an equivalence
$\QGr A\to\QGr B$.
Moreover, $F(A)\cong B(c)$ for some $c\in\mathbb Z$.
Thus $(-c)\circ F$ induces an equivalence sending
$\mathcal O_A$ to $\mathcal O_B$ up to isomorphism.
Consequently,
\begin{equation}\label{e:GtQ}
\GrMod A\simeq\GrMod B
\quad\Longrightarrow\quad
(\QGr A,\mathcal O_A)\simeq(\QGr B,\mathcal O_B)
\quad\Longrightarrow\quad
\QGr A\simeq\QGr B.
\end{equation}
These implications hold both for equivalences and for $k$-linear equivalences.

We next recall some basic facts about cohomology. For $\mathcal M\in\qgr A$ and $i\geq0$, we define the \emph{graded cohomology} of $\mathcal M$ by
\[
H^i(\mathcal M)
:=
\bigoplus_{n\in\mathbb Z}
\Ext_{\qgr A}^i(\mathcal O,\mathcal M(n)).
\]
The quotient functor $\pi:\GrMod A\to\QGr A$ admits a right adjoint
$\omega:\QGr A\to\GrMod A$,
called the \emph{section functor}.
Each $H^i(\mathcal M)$ has a natural graded right $A$-module structure,
and $H^0(\mathcal M)\cong\omega \mathcal M$ as graded right $A$-modules.
By \cite[Proposition~7.2(2)]{AZ}, for every $M\in\GrMod A$, there exists a
natural exact sequence
\begin{equation}\label{e:AZ1}
0\to H_{\mathfrak m}^0(M) \to M \to \omega\mathcal M \to H_{\mathfrak m}^1(M)
\to 0.
\end{equation}
Moreover, if $M\in\grmod A$, then, for every $i\geq1$, there is a natural
isomorphism
\begin{equation}\label{e:AZ2}
H_{\mathfrak m}^{i+1}(M)\cong H^i(\mathcal M)
\end{equation}
of graded right $A$-modules.

\begin{lem}\label{l:section-lc}
Let $A$ be a noetherian connected graded algebra.
For every $\mathcal M\in\QGr A$, we have $\pi\omega \mathcal M \cong \mathcal M$ and
$H_{\mathfrak m}^0(\omega \mathcal M)
=H_{\mathfrak m}^1(\omega \mathcal M)
=0$.
\end{lem}

\begin{proof}
By \cite[Proposition~4.4.3]{Po}, the section functor $\omega$ is fully faithful. Hence the counit $\pi\omega \mathcal M\to \mathcal M$ is an isomorphism.
Moreover, the unit $\omega \mathcal M\to\omega\pi\omega \mathcal M$
is also an isomorphism.
Applying \eqref{e:AZ1} to $\omega \mathcal M$, we obtain $H_{\mathfrak m}^0(\omega \mathcal M)
=H_{\mathfrak m}^1(\omega \mathcal M)
=0$; see also \cite[Proposition~3.14(1)]{AZ}.
\end{proof}

\subsection{AS-regular algebras and duality}
Artin-Schelter regular (AS-regular) algebras form a fundamental class of graded
algebras in noncommutative algebraic geometry.

\begin{dfn}
A noetherian connected graded algebra $A$ is called
\emph{AS-regular} of dimension $d$ and Gorenstein parameter $\ell$ if
$A$ has finite global dimension $d$ and
\[
\Ext_A^i(k,A)\cong
\begin{cases}
k(\ell) & \text{if } i=d,\\
0 & \text{if } i\neq d.
\end{cases}
\]
\end{dfn}
Note that finite Gelfand-Kirillov dimension and the left analogue of the
above Ext condition are automatic by
\cite[Theorem~2.4 and Proposition~3.1]{SZ}.

The class of AS-regular algebras of dimension $d$ with Hilbert series
$H_A(t)=(1-t)^{-d}$ provides a noncommutative generalization of the
polynomial ring $k[x_1,\ldots,x_d]$ with $\deg x_i=1$. Accordingly,
the associated noncommutative projective schemes are called
\emph{noncommutative projective $(d-1)$-spaces}.

Let $A$ be a noetherian AS-regular algebra of dimension $d \geq 2$ with Hilbert series $H_A(t)=(1-t)^{-d}$.
By \cite[Theorem 5.11]{Sm}, $A$ is Koszul.
In particular, the Gorenstein parameter $\ell$ of $A$ is $d$.
By \cite[Theorem 1.2]{Jo}, we have $H_{\mathfrak m}^i(A)=0$ for every $i\neq d$,
and there exists a graded algebra automorphism $\nu \in \GrAut(A)$ such that 
\[DH_{\mathfrak m}^d(A)\cong A_\nu(-d)\]
as graded $A$-bimodules.
Since the autoequivalence $(-)_\nu(-d)$ of $\grmod A$
preserves $\tors A$, it descends to an autoequivalence of
$\qgr A$, which we also denote by $(-)_\nu(-d)$.

We will use the following forms of local and Serre duality for AS-regular algebras.

\begin{thm}\label{t:duality}
\begin{enumerate}
\item
\textnormal{(Local duality \cite[Theorem~2.3]{Jo})}
For $M\in\GrMod A$ and $0\leq i\leq d$, there exist natural isomorphisms
\begin{equation*}
D H_{\mathfrak m}^i(M)
\cong \Ext_A^{d-i}(M,A_\nu(-d))
\cong \Ext_A^{d-i}(M,A(-d))
\end{equation*}
of graded $k$-vector spaces.
Here the second isomorphism follows from $A_\nu\cong A$ as graded right $A$-modules.
\item
\textnormal{(Serre duality \cite[Theorem~A.4 and Corollary~A.5]{DV})}
The functor $S=(-)_\nu(-d)[d-1]$ is a Serre functor on the derived category $\D^b(\qgr A)$. Thus, for
$X,Y\in \D^b(\qgr A)$ and $i\in\mathbb Z$, there exist natural
isomorphisms
\[
\Hom_{\D^b(\qgr A)}(X,Y[i])^*
\cong\Hom_{\D^b(\qgr A)}
(Y,X_\nu(-d)[d-1-i]).
\]
In particular, for $\mathcal M,\mathcal N\in\qgr A$,
\begin{equation}\label{e:SD}
\Ext_{\qgr A}^i(\mathcal M,\mathcal N)^*
\cong
\Ext_{\qgr A}^{d-1-i}(\mathcal N,\mathcal M_\nu(-d)).
\end{equation}
\end{enumerate}
\end{thm}

The category $\qgr A$ is Ext-finite by \cite[Corollary 7.3(3)]{AZ}. Moreover, by Serre duality, we have $\Ext_{\qgr A}^i(\mathcal M,\mathcal N)=0$ for all $\mathcal M,\mathcal N\in\qgr A$ and $i>d-1$.
Therefore, for $\mathcal M,\mathcal N\in\qgr A$, we define the \emph{Euler form} by
\[
\chi(\mathcal M,\mathcal N)
:=
\sum_{i=0}^{d-1}
(-1)^i\dim_k\Ext_{\qgr A}^i(\mathcal M,\mathcal N).
\]
Using \eqref{e:AZ1}, \eqref{e:AZ2}, and the above description of $H_{\mathfrak m}^i(A)$, we have
\begin{equation}\label{e:stext}
\Ext_{\qgr A}^i(\mathcal O(a),\mathcal O(b))
\cong
\begin{cases}
A_{b-a} & \text{if } i=0,\\
(A_{a-b-d})^* & \text{if } i=d-1,\\
0 & \text{if } i \ne 0, d-1
\end{cases}
\end{equation}
for $a,b\in\mathbb Z$ (see also \cite[Theorem~8.1]{AZ}).
Therefore we obtain
\begin{align}\label{e:chiab}
\chi(\mathcal O(a),\mathcal O(b))
=\dim_k A_m + (-1)^{d-1}\dim_k A_{-d-m}
&=\begin{cases}
\displaystyle \binom{m+d-1}{d-1} & \text{if } m\geq0,\\[6pt]
0 & \text{if } -d<m<0,\\[4pt]
\displaystyle (-1)^{d-1}\binom{-m-1}{d-1}
& \text{if } m\leq-d
\end{cases} \notag\\
&=\binom{m+d-1}{d-1},
\end{align}
where $m=b-a$ and the last binomial coefficient is regarded as a polynomial in $m$. In particular,
\begin{equation}\label{e:chiOn}
\chi(\mathcal O(n),\mathcal O(n))=1
\qquad\text{for every }n \in \mathbb Z.
\end{equation}

If $0\to \mathcal M'\to \mathcal M\to \mathcal M''\to0$ is an exact sequence in $\qgr A$, then for every $\mathcal N\in\qgr A$, the long exact sequences of Ext groups imply
\begin{equation}\label{e:chiadd}
\chi(\mathcal M,\mathcal N)=\chi(\mathcal M',\mathcal N)+\chi(\mathcal M'',\mathcal N)
\quad\text{and}\quad
\chi(\mathcal N,\mathcal M)=\chi(\mathcal N,\mathcal M')+\chi(\mathcal N,\mathcal M'').
\end{equation}
Let $K_0(\qgr A)$ denote the Grothendieck group of $\qgr A$.
Thus $K_0(\qgr A)$ is generated by the classes $[\mathcal M]$ of objects
$\mathcal M\in\qgr A$, subject to the relations
\[
[\mathcal M]=[\mathcal M']+[\mathcal M'']
\]
for every exact sequence $0\to \mathcal M'\to \mathcal M\to \mathcal M''\to0$ in $\qgr A$.
The additivity \eqref{e:chiadd} shows that the Euler form induces a bilinear form
\[
\chi:
K_0(\qgr A)\times K_0(\qgr A)
\to
\mathbb Z,
\]
which we also denote by $\chi$.
For related results on Grothendieck groups and Euler forms, see \cite{MS}.

For later use, we also recall the following form of
Serre vanishing for AS-regular algebras.

\begin{lem}[Serre vanishing {\cite[Theorem~7.4(1)]{AZ}}]\label{l:serre}
Let $\mathcal M\in\qgr A$ and $i>0$. Then
\[
H^i(\mathcal M)_n=\Ext_{\qgr A}^i(\mathcal O,\mathcal M(n))=0
\qquad\text{for }n\gg0.
\]
\end{lem}

We conclude this subsection by showing that any equivalence
$\qgr A\to\qgr B$, not necessarily $k$-linear, induces
a derived equivalence that commutes with the Serre functors.

\begin{lem}\label{l:semilinear}
Let $A$ and $B$ be noetherian AS-regular algebras
of dimension at least two, generated in degree one.
Let $F:\qgr A\to\qgr B$ be an equivalence.
Then the following hold.
\begin{enumerate}
\item 
$F$ is $\sigma$-semilinear, that is, there exists an automorphism $\sigma$ of $k$ such that $F(\lambda f)=\sigma(\lambda)F(f)$
for every $\lambda\in k$ and every morphism $f$ in $\qgr A$.
\item For all $\mathcal M,\mathcal N\in\qgr A$, we have
$\chi_B(F(\mathcal M),F(\mathcal N))=\chi_A(\mathcal M,\mathcal N)$.
\item
Write $F$ also for the induced derived equivalence,
and let $S_A$ and $S_B$ be Serre functors on
$\D^b(\qgr A)$ and $\D^b(\qgr B)$, respectively.
Then $FS_A\cong S_BF$.
\end{enumerate}
\end{lem}

\begin{proof}
(1)
We first show that the center
$Z(\qgr A):=\operatorname{End}(\operatorname{Id}_{\qgr A})$
is $k$.
By \cite[Theorem~8.1]{AZ}, we have
$\Hom_{\qgr A}(\mathcal O_A(i),\mathcal O_A(i+j))
\cong A_j$ for all $i,j\in\mathbb Z$.
Let $u\in Z(\qgr A)$.
Since $A_0=k$, we have $u_{\mathcal O_A(i)}=\lambda_i\operatorname{id}_{\mathcal O_A(i)}$
with $\lambda_i\in k$.
Since $A_1\ne0$, choose a nonzero morphism
$f_i:\mathcal O_A(i)\to\mathcal O_A(i+1)$
for each $i\in\mathbb Z$. Then we have
$\lambda_{i+1}f_i
=u_{\mathcal O_A(i+1)}f_i
=f_i u_{\mathcal O_A(i)}
=\lambda_i f_i$,
so all $\lambda_i$ equal some $\lambda\in k$.
For any $\mathcal M\in\qgr A$, choose an epimorphism
$p:\bigoplus_{j=1}^r\mathcal O_A(i_j)\to \mathcal M$.
Then we have $u_{\mathcal M}p
=p\,u_{\bigoplus_j\mathcal O_A(i_j)}
=p(\bigoplus_j u_{\mathcal O_A(i_j)})
=\lambda p$.
Since $p$ is an epimorphism,
$u_{\mathcal M}=\lambda\operatorname{id}_{\mathcal M}$.
Hence $Z(\qgr A)=k$, and similarly $Z(\qgr B)=k$.

Consequently, $F$ induces an automorphism $\sigma$ of $k$
such that
$F(\lambda\operatorname{id}_{\mathcal M})
=\sigma(\lambda)\operatorname{id}_{F(\mathcal M)}$
for every $\lambda\in k$ and $\mathcal M\in\qgr A$.
Therefore, for every morphism $f:\mathcal M\to \mathcal N$ in $\qgr A$, we have
\[
F(\lambda f)
=F\bigl((\lambda\operatorname{id}_{\mathcal N})\circ f\bigr)
=\sigma(\lambda)F(f).
\]

(2) By (1), the bijections on Ext groups induced by $F$ are $\sigma$-semilinear.
Thus the dimensions of Ext groups over $k$ are preserved,
and the equality follows.

(3)
By (1), the induced equivalence $F:\D^b(\qgr A)\to\D^b(\qgr B)$ is again $\sigma$-semilinear.
For $X,Y\in\D^b(\qgr A)$, the $\sigma$-semilinear bijection
\[
F_{X,Y}:\Hom_{\D^b(\qgr A)}(X,Y) \to\Hom_{\D^b(\qgr B)}(F(X),F(Y))
\]
induces a bijection
\[
G_{X,Y}:\Hom_{\D^b(\qgr A)}(X,Y)^*
\to\Hom_{\D^b(\qgr B)}(F(X),F(Y))^*;
\quad
\ell\mapsto\sigma\circ\ell\circ F_{X,Y}^{-1}.
\]
Full faithfulness and Serre duality give natural bijections
{\small
\[
\xymatrix@R=2em@C=1.5em{
\Hom_{\D^b(\qgr B)}(F(Y),FS_A(X))
\ar[d]_{F_{Y,S_A(X)}^{-1}}^-{\wr}
&\Hom_{\D^b(\qgr B)}(F(X),F(Y))^* \ar[r]^-{\sim}
&\Hom_{\D^b(\qgr B)}(F(Y),S_BF(X)).\\
\Hom_{\D^b(\qgr A)}(Y,S_A(X))\ar[r]^-{\sim}
&\Hom_{\D^b(\qgr A)}(X,Y)^*
\ar[u]_{G_{X,Y}}^-{\wr}
}
\]
}Since $F$ is essentially surjective, the Yoneda lemma
yields a natural isomorphism $FS_A\cong S_BF$.
\end{proof}

\subsection{Hilbert polynomials and numerical invariants}

We continue to assume that $A$ is a noetherian AS-regular algebra of
dimension $d\geq2$ with Hilbert series $H_A(t)=(1-t)^{-d}$.
Every $M\in\grmod A$ admits a minimal graded free resolution
\begin{equation}\label{e:mfr}
0\to F_r\to\cdots\to F_1\to F_0\to M\to0,
\end{equation}
where $r\leq d$ and $F_i=\bigoplus_{j=1}^{\beta_i}A(-a_{ij})$ for some integers $a_{ij}$.
By additivity of Hilbert series,
\[
H_M(t)=H_A(t)q_M(t)
      =\frac{q_M(t)}{(1-t)^d},
\qquad \text{where $q_M(t):=
\sum_{i=0}^{r}(-1)^i\sum_{j=1}^{\beta_i}t^{a_{ij}}
\in\mathbb Z[t,t^{-1}]$.}
\]
If $M,N\in\grmod A$ satisfy $\pi M\cong\pi N$,
then $\dim_kM_n=\dim_kN_n$ for $n\gg0$,
so $H_M(t)-H_N(t)\in\mathbb Z[t,t^{-1}]$.
Therefore we have
\[
q_M(t)-q_N(t)
=(1-t)^d(H_M(t)-H_N(t))
\in(1-t)^d\mathbb Z[t,t^{-1}].
\]
Since $d\geq2$, it follows that
$q_M(1)=q_N(1)$ and $q_M'(1)=q_N'(1)$.
Thus, for $\mathcal M\in\qgr A$, the integers
\[
\rk \mathcal M:=q_M(1),
\qquad
\deg \mathcal M:=-q_M'(1)
\]
are independent of the choice of $M$.
We call $\rk \mathcal M$ and $\deg \mathcal M$ the \emph{rank} and
\emph{degree} of $\mathcal M$, respectively.
In the case of noncommutative projective planes, the same
definition of rank is used in \cite[Section~3.3]{DV2}
and \cite[Appendix~A]{AOU}.
The rank and degree are additive on short exact sequences in $\qgr A$.
Moreover, we have
\[
\rk \mathcal M(n)=\rk \mathcal M
\quad\text{and}\quad
\deg \mathcal M(n)=\deg \mathcal M+n\rk \mathcal M.
\]
In particular,
\begin{equation}\label{e:Orankdeg}
\rk\mathcal O(n)=1
\quad\text{and}\quad
\deg\mathcal O(n)=n.
\end{equation}

Define
\begin{equation}\label{e:Cd}
C_d(z):=\binom{z+d-1}{d-1}
=\frac{(z+d-1)\cdots(z+2)(z+1)}{(d-1)!}\ \in \mathbb Q[z].
\end{equation}
Then $\dim_k A_n=C_d(n)$ for $n\geq0$, and \eqref{e:chiab} gives
\begin{equation}\label{e:chiO}
\chi(\mathcal O(a),\mathcal O(b))=C_d(b-a)
\quad\text{for all }a,b\in\mathbb Z.
\end{equation}
For $\mathcal M=\pi M\in\qgr A$, write
$q_M(t)=\sum_{a\in\mathbb Z}e_at^a$ and set
\[
P_{\mathcal M}(z):=\sum_{a\in\mathbb Z}e_aC_d(z-a)\ \in \mathbb Q[z].
\]
Since only finitely many $e_a$ are nonzero, for $n\gg0$, we have
\[
P_{\mathcal M}(n)
=\sum_a e_aC_d(n-a)
=\sum_a e_a\dim_k A_{n-a}
= \dim_k M_n,
\]
so $P_{\mathcal M}(z)$ depends only on $\mathcal M$ and will be called the \emph{Hilbert polynomial} of $\mathcal M$.
By \eqref{e:chiO}, we have
$P_{\mathcal M}(n)=\chi(\mathcal O,\mathcal M(n))$
for all $n\in\mathbb Z$, so Hilbert polynomials are additive on short exact sequences.

\begin{lem}\label{l:HP}
Let $\mathcal M\in\qgr A$. If $P_{\mathcal M}=0$, then $\mathcal M=0$.
\end{lem}

\begin{proof}
If $P_{\mathcal M}=0$, then $M_n=0$ for $n\gg0$.
Since $M$ is finitely generated and bounded below, $M$ is
finite-dimensional. Hence $\mathcal M=0$.
\end{proof}

Since
\[
C_d(z)
=
\frac{1}{(d-1)!}z^{d-1}
+
\frac{d}{2(d-2)!}z^{d-2}
+\text{lower degree terms},
\]
we have
\[
C_d(z-a)
=
\frac{1}{(d-1)!}z^{d-1}
+
\frac{d-2a}{2(d-2)!}z^{d-2}
+\text{lower degree terms}.
\]
Since
$\sum_a e_a=q_M(1)=\rk \mathcal M$ and
$\sum_a ae_a=q_M'(1)=-\deg \mathcal M$,
it follows that
\begin{equation}\label{e:HP}
P_{\mathcal M}(z)
=
\frac{\rk \mathcal M}{(d-1)!}z^{d-1}
+
\frac{d\rk \mathcal M+2\deg \mathcal M}{2(d-2)!}z^{d-2}
+\text{lower degree terms}.
\end{equation}

\begin{lem}\label{l:rank}
For every $\mathcal M\in\qgr A$, we have $\rk \mathcal M\geq0$.
\end{lem}

\begin{proof}
Suppose that $\rk \mathcal M<0$. By \eqref{e:HP}, the leading coefficient of $P_{\mathcal M}(z)$ is $\rk \mathcal M/(d-1)!<0$. Hence $P_{\mathcal M}(n)<0$ for $n\gg0$.
This contradicts the fact that $P_{\mathcal M}(n)=\dim_k M_n\geq0$ for $n\gg0$.
\end{proof}

\begin{lem}\label{l:deg}
If $\mathcal M\in\qgr A$ has rank zero, then $\deg \mathcal M\geq0$.
\end{lem}

\begin{proof}
If $\rk \mathcal M=0$, then \eqref{e:HP} gives
\[
P_{\mathcal M}(z)
=
\frac{\deg \mathcal M}{(d-2)!}z^{d-2}
+\text{lower degree terms}.
\]
Since $P_{\mathcal M}(n)=\dim_k M_n\geq0$ for $n\gg0$, we have $\deg \mathcal M\geq0$.
\end{proof}

\subsection{Rank and the Euler form}

We continue to assume that $A$ is a noetherian AS-regular algebra of
dimension $d\geq2$ with Hilbert series $H_A(t)=(1-t)^{-d}$.

By Theorem \ref{t:duality}(2), the Serre functor on $\D^b(\qgr A)$ is
$S=(-)_\nu(-d)[d-1]$.
We define an autoequivalence of $\D^b(\qgr A)$ by
\[
\kappa:=S^{-1}[d-1]=(-)_{\nu^{-1}}(d).
\]
Clearly $\kappa$ restricts to an autoequivalence of $\qgr A$.
For every $a,n\in\mathbb Z$, we have
\begin{equation}\label{e:kappaO}
\kappa^n\mathcal O(a) \cong \pi(A_{\nu^{-n}}(a+dn)) \cong \pi(A(a+dn)) \cong \mathcal O(a+dn).
\end{equation}
Thus, for every $\mathcal M\in\qgr A$, $a\in\mathbb Z$, and $1\leq q\leq d-1$, Serre duality \eqref{e:SD},
\eqref{e:kappaO}, and Serre vanishing give
\begin{align}\label{e:ns-serre}
\Ext_{\qgr A}^{d-1-q}(\kappa^{n+1}\mathcal M,\mathcal O(a))^* 
&\cong \Ext_{\qgr A}^q(\mathcal O(a),\kappa^n\mathcal M) \notag \\
&\cong \Ext_{\qgr A}^q(\mathcal O(a-dn),\mathcal M) \notag \\
&\cong H^q(\mathcal M)_{dn-a}=0
\qquad\text{for }n\gg0.
\end{align}

By \eqref{e:HP}, the Hilbert polynomial $P_{\mathcal M}(n)=\chi(\mathcal O(-n),\mathcal M)$ determines $\rk\mathcal M$.
However, since this expression involves the objects $\mathcal O(-n)$, the invariance of rank under equivalences is not immediate.
If $A$ is a domain, one can check that $\rk$ agrees with Smith's notion of rank and is therefore intrinsic to the abelian category $\qgr A$; see \cite[Section~3 and Theorem~4.5]{SmInt}.
By considering the values $\chi(\mathcal M,\kappa^n\mathcal M)$, we can recover $\rk\mathcal M$ directly from the Euler form and $\kappa$.

\begin{prop}\label{p:crank}
For every $\mathcal M\in\qgr A$, there exists a unique
polynomial $\Phi_{\mathcal M}(z)\in\mathbb Q[z]$ satisfying
$\Phi_{\mathcal M}(n)
=\chi(\mathcal M,\kappa^n\mathcal M)$
for every $n\in\mathbb Z$.
This polynomial has degree at most $d-1$, and the
coefficient of $z^{d-1}$ is
\[
\frac{d^{d-1}}{(d-1)!}(\rk \mathcal M)^2.
\]
In particular, $\rk \mathcal M$ is determined by
the Euler form and $\kappa$.
\end{prop}

\begin{proof}
Write $q_M(t)=\sum_{a\in\mathbb Z}e_at^a$.
By the minimal graded free resolution \eqref{e:mfr}, we have
$[\mathcal M]=\sum_a e_a[\mathcal O(-a)]$ in $K_0(\qgr A)$.
By the exactness of $\kappa$ and \eqref{e:kappaO}, we have
$[\kappa^n\mathcal M]=\sum_b e_b[\mathcal O(dn-b)]$ in $K_0(\qgr A)$.
The bilinearity of the Euler form and \eqref{e:chiO} give
\begin{equation}\label{e:chixkx}
\chi(\mathcal M,\kappa^n\mathcal M)
=\sum_{a,b}e_ae_b
  \chi(\mathcal O(-a),\mathcal O(dn-b))
=\sum_{a,b}e_ae_b C_d(dn+a-b).
\end{equation}
We define
\[
\Phi_{\mathcal M}(z):=\sum_{a,b}e_ae_b C_d(dz+a-b).
\]
Then \eqref{e:chixkx} shows $\Phi_{\mathcal M}(n)=\chi(\mathcal M,\kappa^n\mathcal M)$
for every $n\in\mathbb Z$.
Uniqueness is clear.
Since $C_d(z)$ has degree $d-1$, it follows that $\Phi_{\mathcal M}(z)$ has degree at most $d-1$.

By \eqref{e:Cd}, the coefficient of $z^{d-1}$ in
$C_d(dz+a-b)$ is $d^{d-1}/(d-1)!$.
Hence the coefficient of $z^{d-1}$ in $\Phi_{\mathcal M}(z)$ is
\[
\frac{d^{d-1}}{(d-1)!}
\sum_{a,b}e_ae_b
=
\frac{d^{d-1}}{(d-1)!}
\Bigl(\sum_a e_a\Bigr)^2
=
\frac{d^{d-1}}{(d-1)!}
(q_M(1))^2
=
\frac{d^{d-1}}{(d-1)!}
(\rk \mathcal M)^2.
\]

Since $\Phi_{\mathcal M}(z)$ is determined by the values
$\chi(\mathcal M,\kappa^j\mathcal M)$ for $0\leq j\leq d-1$, so is $(\rk \mathcal M)^2$.
Moreover, $\rk \mathcal M\geq0$ by Lemma~\ref{l:rank}, so the last assertion follows.
\end{proof}

For $d=4$, the rank admits the following simpler explicit formula.

\begin{cor}\label{c:rank}
Suppose that $d=4$. Then, for every $\mathcal M\in\qgr A$, we have
\[
\rk \mathcal M
=
\sqrt{\frac{\chi(\mathcal M,\kappa \mathcal M)-3\chi(\mathcal M,\mathcal M)}{32}}.
\]
\end{cor}

\begin{proof}
Let $\Phi_{\mathcal M}(z)$ be as in Proposition~\ref{p:crank}.
Since $S=\kappa^{-1}[3]$, Serre duality \eqref{e:SD} gives
\[
\Phi_{\mathcal M}(n)=\chi(\mathcal M,\kappa^n\mathcal M)=-\chi(\kappa^n\mathcal M,\kappa^{-1}\mathcal M)=-\Phi_{\mathcal M}(-n-1)
\]
for every $n\in\mathbb Z$. Hence $\Phi_{\mathcal M}(z)=-\Phi_{\mathcal M}(-z-1)$,
so $\Phi_{\mathcal M}(z)$ is odd as a polynomial in $z+\mfrac12$.
By Proposition~\ref{p:crank}, we can write
\[
\Phi_{\mathcal M}(z)
=\frac{32}{3}(\rk \mathcal M)^2\Bigl(z+\frac12\Bigr)^3
+b\Bigl(z+\frac12\Bigr)
\]
for some $b\in\mathbb Q$. Then one can directly verify that $\chi(\mathcal M,\kappa \mathcal M)-3\chi(\mathcal M,\mathcal M)
=\Phi_{\mathcal M}(1)-3\Phi_{\mathcal M}(0)
=32(\rk \mathcal M)^2$.
The result follows from Lemma~\ref{l:rank}.
\end{proof}

\subsection{Rank and torsion-free objects}

We continue to assume that $A$ is a noetherian AS-regular
algebra of dimension $d\geq2$ with Hilbert series $H_A(t)=(1-t)^{-d}$.
We define torsion-free objects in terms of rank as follows.

\begin{dfn}
An object $\mathcal M\in\qgr A$ is called \emph{torsion-free} if it has no
nonzero subobject of rank zero.
\end{dfn}

Note that an object $\mathcal M\in\qgr A$ is torsion-free if and only if
$\Hom_{\qgr A}(\mathcal T,\mathcal M)=0$ for every object $\mathcal T\in\qgr A$ of rank zero.
Indeed, if $\mathcal M$ is torsion-free, then the image of every morphism
$\mathcal T\to \mathcal M$ has rank zero, so it is zero. The converse is clear.

Torsion-free objects are clearly closed under subobjects.
They are also closed under extensions, as follows.
\begin{lem}\label{l:tfec}
Torsion-free objects in $\qgr A$ are closed under extensions.
More precisely, if $0\to \mathcal M_1\to \mathcal M\to \mathcal M_2\to0$ is exact in $\qgr A$ and $\mathcal M_1$ and $\mathcal M_2$ are torsion-free, then $\mathcal M$ is torsion-free.
\end{lem}

\begin{proof}
Let $\mathcal T\in\qgr A$ have rank zero.
Since $\mathcal M_1$ and $\mathcal M_2$ are torsion-free objects, we have $\Hom_{\qgr A}(\mathcal T,\mathcal M_1)
=\Hom_{\qgr A}(\mathcal T,\mathcal M_2)=0$.
The left exactness of $\Hom_{\qgr A}(\mathcal T,-)$ implies
$\Hom_{\qgr A}(\mathcal T,\mathcal M)=0$.
Hence $\mathcal M$ is torsion-free.
\end{proof}

For the remainder of this subsection, we assume that $A$ is a domain.
\footnote{In a recent preprint, Chen and Liu \cite{CL}
prove that every noetherian connected graded AS-regular algebra is a domain.
In this paper, we present our arguments in a form that is independent
of this result.}
We now express rank as a graded dimension over the graded quotient ring of $A$.

Since $A$ is a noetherian domain, its graded quotient ring $Q_{\mathrm{gr}}(A)$ exists and is a graded division ring;
see \cite[Corollary~8.4.6]{NO}. It is obtained by inverting all nonzero homogeneous elements of $A$.
By \cite[Proposition~2.1.16]{MR}, $Q_{\mathrm{gr}}(A)$ is flat as a left $A$-module. Hence the graded localization functor $-\otimes_A Q_{\mathrm{gr}}(A): \GrMod A \to \GrMod Q_{\mathrm{gr}}(A)$ is exact.

For a graded right $Q_{\mathrm{gr}}(A)$-module $V$, we write
$\dim_{Q_{\mathrm{gr}}(A)}V$
for the cardinality of a homogeneous basis.
This is well-defined by \cite[Proposition~4.6.1]{NO}.

Let $\mathcal M = \pi M \in\qgr A$. Applying the graded localization functor to the minimal graded free resolution \eqref{e:mfr}, we obtain
\[
\dim_{Q_{\mathrm{gr}}(A)}
  (M\otimes_A Q_{\mathrm{gr}}(A))
=\sum_{i=0}^r(-1)^i
  \dim_{Q_{\mathrm{gr}}(A)}
  (F_i\otimes_A Q_{\mathrm{gr}}(A))
=\sum_{i=0}^r(-1)^i\beta_i
=q_M(1).
\]
Hence we have
\begin{equation}\label{e:rankfor}
\rk \mathcal M
=\dim_{Q_{\mathrm{gr}}(A)}
  (M\otimes_A Q_{\mathrm{gr}}(A)).
\end{equation}
The rank formula \eqref{e:rankfor} gives the following sufficient condition for torsion-freeness.

\begin{lem}\label{l:tfq}
Let $\mathcal M=\pi M \in\qgr A$.
If the natural map
$M\to M\otimes_AQ_{\mathrm{gr}}(A)$
is injective, then $\mathcal M$ is torsion-free.
\end{lem}

\begin{proof}
Let $\mathcal N\subset\mathcal M$ be a subobject of rank zero.
Choose a graded submodule $N\subset M$ such that
$\pi N\cong\mathcal N$.
By \eqref{e:rankfor}, we have
$N\otimes_AQ_{\mathrm{gr}}(A)=0$.
The composite
\[
N\hookrightarrow M\to M\otimes_AQ_{\mathrm{gr}}(A)
\]
factors through $N\otimes_AQ_{\mathrm{gr}}(A)$ and is therefore zero.
Since it is injective by hypothesis, we obtain $N=0$,
and hence $\mathcal N=0$.
Thus $\mathcal M$ is torsion-free.
\end{proof}

\begin{lem}\label{l:Obasic}
For every $n\in\mathbb Z$, the object $\mathcal O(n)$ is torsion-free of rank one and satisfies $\chi(\mathcal O(n),\mathcal O(n))=1$.
\end{lem}

\begin{proof}
We have $\rk\mathcal O(n)=1$ by \eqref{e:Orankdeg}.
Since the natural map $A(n)\to A(n)\otimes_A Q_{\mathrm{gr}}(A)$ is injective, Lemma~\ref{l:tfq} shows that $\mathcal O(n)$ is torsion-free.
Finally, $\chi(\mathcal O(n),\mathcal O(n))=1$ by \eqref{e:chiOn}.
\end{proof}

\begin{lem}\label{l:tfone}
Let $\mathcal M,\mathcal N\in\qgr A$ be torsion-free objects of rank one.
Then every nonzero morphism $f:\mathcal M\to \mathcal N$ in $\qgr A$ is a monomorphism.
\end{lem}

\begin{proof}
Since $\Im f$ is a nonzero subobject of the torsion-free object $\mathcal N$, we have $\rk(\Im f)>0$.
On the other hand, the additivity of rank gives
$\rk(\Ker f)+\rk(\Im f)
=\rk \mathcal M
=1$.
Hence $\rk(\Im f)=1$ and $\rk(\Ker f)=0$.
Since $\Ker f$ is a subobject of the torsion-free object $\mathcal M$, we obtain $\Ker f=0$.
\end{proof}

We next show that every torsion-free object embeds into a finite direct sum of objects $\mathcal O(s)$.

\begin{lem}\label{l:tfrep}
Let $\mathcal M\in\qgr A$ be torsion-free. Then there exists $M\in\grmod A$
such that $\mathcal M\cong\pi M$ and the natural map
$M\to M\otimes_AQ_{\mathrm{gr}}(A)$ is injective.
\end{lem}

\begin{proof}
Choose $M'\in\grmod A$ such that $\mathcal M\cong\pi M'$, and set
$K:=\Ker(M'\to M'\otimes_A Q_{\mathrm{gr}}(A))$.
Since this map is graded and $A$ is noetherian,
we have $K\in\grmod A$.
Moreover, $K\otimes_A Q_{\mathrm{gr}}(A)=0$,
so \eqref{e:rankfor} shows $\rk \mathcal K=0$.
The inclusion $K\hookrightarrow M'$ induces a monomorphism
$\mathcal K\hookrightarrow\pi M'\cong \mathcal M$.
Since $\mathcal M$ is torsion-free, we have $\mathcal K=0$.
Hence $K$ is finite-dimensional.

Set $M=M'/K\in\grmod A$.
Then $\pi M\cong\pi M'\cong \mathcal M$.
Furthermore, the induced map $M\to M\otimes_A Q_{\mathrm{gr}}(A)$ is injective.
\end{proof}

\begin{lem}\label{l:tfembed}
Let $\mathcal M\in\qgr A$ be torsion-free, and set $r:=\rk \mathcal M$.
Then there exists a monomorphism
$\mathcal M\to\bigoplus_{j=1}^r\mathcal O(s_j)$
for some integers $s_1,\ldots,s_r$.
\end{lem}

\begin{proof}
By Lemma~\ref{l:tfrep}, choose $M\in\grmod A$ such that
$\mathcal M \cong \pi M$ and the natural map
$\iota:M\to M\otimes_A Q_{\mathrm{gr}}(A)$ is injective.
Put $r=\rk \mathcal M$.
By \eqref{e:rankfor}, we can choose integers
$t_1,\ldots,t_r$ and a graded right
$Q_{\mathrm{gr}}(A)$-module isomorphism
\[
\varphi:M\otimes_A Q_{\mathrm{gr}}(A)
\to\bigoplus_{j=1}^r Q_{\mathrm{gr}}(A)(t_j).
\]
Let $m_1,\ldots,m_t$ be homogeneous generators of $M$, and write
$\varphi(\iota(m_i))=:(q_{i1},\ldots,q_{ir})$,
where each $q_{ij}\in Q_{\mathrm{gr}}(A)$ is homogeneous.
For each $j$, the graded left Ore condition allows us to choose
a nonzero homogeneous element $d_j\in A$ such that
$d_jq_{ij}\in A$ for all $i$; see \cite[Lemma~8.1.1]{NO}.

Set $s_j:=t_j+\deg d_j$ for $1\leq j\leq r$. Define a graded right $A$-module homomorphism
\[
\delta: \bigoplus_{j=1}^r Q_{\mathrm{gr}}(A)(t_j)
\to
\bigoplus_{j=1}^r Q_{\mathrm{gr}}(A)(s_j);
\qquad
(w_1,\ldots,w_r)\mapsto(d_1w_1,\ldots,d_rw_r).
\]
Since each $d_j$ is invertible in $Q_{\mathrm{gr}}(A)$,
the map $\delta$ is injective.
Moreover, $\delta\varphi\iota$ induces an injective graded
right $A$-module homomorphism
$M\to\bigoplus_{j=1}^r A(s_j)$.
Applying the exact functor $\pi$ gives a monomorphism
$\mathcal M\to\bigoplus_{j=1}^r\mathcal O(s_j)$,
which has the required form.
\end{proof}

For torsion-free sheaves on noncommutative projective planes,
finite generation of section modules and a bound on their
projective dimension are established in \cite[Proposition~3.4.1]{DV2}.
We prove analogous results in higher dimensions.

\begin{prop}\label{p:secfg}
Let $\mathcal M\in\qgr A$ be torsion-free. Then there exists a monomorphism
$\omega\mathcal M\to\bigoplus_{j=1}^m A(s_j)$ in $\GrMod A$
for some integers $s_1,\ldots,s_m$.
In particular, $\omega\mathcal M\in\grmod A$.
\end{prop}

\begin{proof}
By Lemma~\ref{l:tfembed}, there exists a monomorphism
$\mathcal M\to\bigoplus_{j=1}^m\mathcal O(s_j)$
in $\qgr A$ for some $s_1,\ldots,s_m \in \mathbb Z$.
Viewing this as a monomorphism in $\QGr A$ and applying the section functor
$\omega:\QGr A\to\GrMod A$,
which is left exact, we obtain a monomorphism
$\omega \mathcal M\to
\bigoplus_{j=1}^m\omega\mathcal O(s_j)$
in $\GrMod A$.
Since $H_{\mathfrak m}^0(A(s))=H_{\mathfrak m}^1(A(s))=0$,
\eqref{e:AZ1} gives
$\omega\mathcal O(s)\cong A(s)$
for every $s\in\mathbb Z$. Hence
we have a monomorphism
$\omega \mathcal M\to\bigoplus_{j=1}^m A(s_j)$ in $\GrMod A$.
Since $A$ is noetherian, $\omega \mathcal M$ is finitely generated, that is, $\omega \mathcal M\in\grmod A$.
\end{proof}

\begin{lem}\label{l:ext}
Let $0\neq M\in\grmod A$ with $\projdim_A M=q$.
Then $\Ext_A^q(M,A)\ne0$.
\end{lem}

\begin{proof}
This follows from \cite[Lemma~3.3]{Jo2}.
\end{proof}

\begin{cor}\label{c:pd2}
Let $\mathcal M\in\qgr A$ be torsion-free. Then $\projdim_A\omega \mathcal M\leq d-2$.
\end{cor}

\begin{proof}
By Proposition~\ref{p:secfg}, $\omega \mathcal M$ is finitely generated.
By Lemma~\ref{l:section-lc} and local duality, we have
$\Ext_A^{d-1}(\omega \mathcal M,A)=\Ext_A^d(\omega \mathcal M,A)=0$.
Since $\gldim A=d$, Lemma~\ref{l:ext}
gives $\projdim_A\omega \mathcal M\leq d-2$.
\end{proof}

\subsection{Recognition on noncommutative projective lines and planes}

To prove our main rigidity theorem, we need to obtain
an intrinsic characterization of the objects $\mathcal O(n)$
when $d=4$.
Before turning to this case, we discuss the cases $d=2,3$.
In these cases, $A$ is a domain by \cite[Theorem~3.9]{ATV}.
The case $d=2$ follows immediately from Corollary~\ref{c:pd2}.
For $d=3$, the characterization below appears in \cite[Proposition~A.2]{AOU}.
It is used there to recover the objects $\mathcal O(n)$ intrinsically from the abelian category; see \cite[Corollary~A.7 and Theorem~A.8]{AOU}.
The characterization for $d=3$ also follows from \cite[Corollary~6.2 and Lemma~6.4]{NS}.
Here we give a direct proof for $d=3$, using an argument
similar to part of the proof for $d=4$.

\begin{prop}\label{p:lowdim}
Let $A$ be a noetherian AS-regular algebra of dimension
$d$ with Hilbert series $H_A(t)=(1-t)^{-d}$, and let $\mathcal E\in\qgr A$.
\begin{enumerate}
\item Assume $d=2$. Then $\mathcal E\cong\mathcal O(n)$ for some $n \in\mathbb Z$ if and only if $\mathcal E$ is rank-one
torsion-free.
\item Assume $d=3$. Then $\mathcal E\cong\mathcal O(n)$ for some $n \in\mathbb Z$ if and only if $\mathcal E$ is rank-one
torsion-free and $\chi(\mathcal E,\mathcal E)=1$.
\end{enumerate}
\end{prop}

\begin{proof}
By Lemma~\ref{l:Obasic}, the ``only if'' direction holds in both cases.

Suppose first that $d=2$ and that $\mathcal E$ is rank-one torsion-free.
By Proposition~\ref{p:secfg} and Corollary~\ref{c:pd2},
$\omega \mathcal E$ is a finitely generated graded projective
right $A$-module, and hence graded free.
Since $\rk \mathcal E=1$, we have $\omega \mathcal E\cong A(n)$
for some $n\in\mathbb Z$.
Applying $\pi$, we obtain $\mathcal E\cong\mathcal O(n)$.

Now suppose that $d=3$ and that $\mathcal E$ is rank-one torsion-free
with $\chi(\mathcal E,\mathcal E)=1$.
Replacing $\mathcal E$ by $\mathcal E(-\deg \mathcal E)$, we may assume without loss of generality that $\deg \mathcal E=0$.
Choose $E\in\grmod A$ with $\pi E\cong\mathcal E$, and write $q_E(t)=\sum_j e_jt^j$.
Then $\sum_j e_j=\rk \mathcal E=1$ and
$\sum_j je_j=-\deg \mathcal E=0$.
By \eqref{e:chiO} and the bilinearity of the Euler form, we have
\begin{align*}
\chi(\mathcal O,\mathcal E)
&
=\sum_j e_j\chi(\mathcal O,\mathcal O(-j))
=\sum_j e_jC_3(-j)
=\sum_j e_j\Bigl(1-\frac32j+\frac12j^2\Bigr)
=1+\frac12\sum_j j^2e_j,\\
\chi(\mathcal E,\mathcal E)
&
=\sum_{j,l}e_je_l\chi(\mathcal O(-j),\mathcal O(-l))
=\sum_{j,l}e_je_lC_3(j-l)
=\sum_{j,l}e_je_l
  \Bigl(1+\frac32(j-l)+\frac12(j-l)^2\Bigr)\\
&=1+\frac12\sum_{j,l}e_je_l(j-l)^2
=1+\sum_j j^2e_j.
\end{align*}
Therefore $\chi(\mathcal E,\mathcal E)=2\chi(\mathcal O,\mathcal E)-1$.
Since $\chi(\mathcal E,\mathcal E)=1$, we obtain $\chi(\mathcal O,\mathcal E)=1$
and $\sum_j j^2e_j=0$.
Hence
\[
P_{\mathcal E}(z)
=\sum_j e_jC_3(z-j)
=C_3(z)\sum_j e_j
-\Bigl(z+\frac32\Bigr)\sum_j je_j
+\frac12\sum_j j^2e_j
=C_3(z)=P_{\mathcal O}(z).
\]

By Serre duality \eqref{e:SD} and
$\mathcal O_\nu\cong\mathcal O$, we have
\begin{equation}\label{e:HomEO}
\Ext_{\qgr A}^2(\mathcal O,\mathcal E)
\cong \Hom_{\qgr A}(\mathcal E,\mathcal O(-3))^*.
\end{equation}
Suppose that there exists a nonzero morphism
$f:\mathcal E\to\mathcal O(-3)$.
Then $f$ is a monomorphism by Lemma~\ref{l:tfone},
so $\Coker f$ has rank zero and degree $-3$,
contradicting Lemma~\ref{l:deg}.
Therefore both sides of \eqref{e:HomEO} vanish.
Since $\chi(\mathcal O,\mathcal E)=1$, we have
\[
\dim_k\Hom_{\qgr A}(\mathcal O,\mathcal E)
=\dim_k\Ext_{\qgr A}^1(\mathcal O,\mathcal E)+1\geq1.
\]
Hence there exists a nonzero morphism $g:\mathcal O\to \mathcal E$.
By Lemma~\ref{l:tfone}, $g$ is a monomorphism.
Since $P_{\mathcal E}=P_{\mathcal O}$, it follows that $P_{\Coker g}=0$,
and hence $\Coker g=0$ by Lemma~\ref{l:HP}.
Thus $\mathcal E\cong\mathcal O$.
\end{proof}

We next show that the characterizations in Proposition~\ref{p:lowdim}
are intrinsic to the abelian category $\qgr A$.
The following two lemmas also hold in higher dimensions.

\begin{lem}\label{l:dim-hilbert}
Let $A$ be a noetherian AS-regular algebra of dimension $d$
with Hilbert series $H_A(t)=(1-t)^{-d}$,
and let $B$ be a noetherian AS-regular algebra.
If $\qgr A\simeq\qgr B$, then $B$ has dimension $d$
and Hilbert series $H_B(t)=(1-t)^{-d}$.
\end{lem}

\begin{proof}
Let $\ell$ be the Gorenstein parameter of $B$, and set $p(t):=H_B(t)^{-1}$.
By \cite[Proposition~3.1(3),(4)]{SZ}, we have
$p(t)\in\mathbb Z[t]$, $p(0)=1$, and $\deg p=\ell\geq\gldim B$.
By \cite[Theorem~2.3]{MS}, we obtain
\[
\ell
=\operatorname{rank}_{\mathbb Z}K_0(\qgr B)
=\operatorname{rank}_{\mathbb Z}K_0(\qgr A)
=d.
\]
If $d=0,1$, the minimal graded free resolution of $k_B$
gives $B\cong k$ and $B\cong k[x]$ with $\deg x=1$,
respectively, so the assertion follows.

Suppose that $d\geq2$.
By \cite[Proposition~2.6.3]{DV}, we have $\gldim(\qgr B)=\gldim(\qgr A)=d-1$,
and hence $\gldim B=d$.
Since $\ell=\gldim B$, we see that the minimal graded free resolution
of $k_B$ is linear. Thus $B$ is Koszul. In particular, it is generated in degree one.

Let $F:\qgr A\to\qgr B$ be an equivalence,
and let $G$ be a quasi-inverse of $F$.
Let $S_B$ be the Serre functor on $\D^b(\qgr B)$ and put $\kappa_B:=S_B^{-1}[d-1]$.
As in \eqref{e:kappaO}, we have
$\kappa_B^n\mathcal O_B\cong\mathcal O_B(dn)$
for every $n\in\mathbb Z$.
It follows from Lemma~\ref{l:semilinear}(3) that
\begin{equation}\label{e:hilb}
G(\mathcal O_B(dn))\cong
G(\kappa_B^n\mathcal O_B)\cong
\kappa_A^nG(\mathcal O_B).
\end{equation}
Choose $M \in \grmod B$ such that $F(\mathcal O_A) \cong\pi M$.
Since $B$ is generated in degree one, 
there exists  an integer $q \gg 0$ such that
$M_{\geq dq}$ is generated by $M_{dq}$.
Since $F(\mathcal O_A) \cong \pi M_{\geq dq}$,
we have an epimorphism
$\mathcal O_B(-dq)^{\oplus s}\to F(\mathcal O_A)$
in $\qgr B$ for some positive integer $s$.
Applying $G$ and using \eqref{e:hilb}, we obtain an epimorphism
$(\kappa_A^{-q}G(\mathcal O_B))^{\oplus s} \cong  G(\mathcal O_B(-dq))^{\oplus s}\to \mathcal O_A$ in $\qgr A$.
This yields
\[
s\rk_A G(\mathcal O_B) =s\rk_A \kappa_A^{-q}G(\mathcal O_B)  = \rk_A (\kappa_A^{-q}G(\mathcal O_B))^{\oplus s} \geq \rk_A \mathcal O_A =1.
\]
Hence $\rk_A G(\mathcal O_B)>0$.
By \cite[Theorem~8.1]{AZ}, Lemma~\ref{l:semilinear}(2), and \eqref{e:hilb}, we have
\[
\dim_k B_{dn}
=\chi_{B}(\mathcal O_B,\mathcal O_B(dn))
=\chi_{A}(G(\mathcal O_B),G(\mathcal O_B(dn)))
=\chi_{A}(G(\mathcal O_B),\kappa_A^nG(\mathcal O_B))
\]
for every $n \geq0$.
Since $\rk_A G(\mathcal O_B)>0$, Proposition~\ref{p:crank} shows that
$\dim_k B_{dn}$ is a polynomial in $n$ of degree $d-1$ with positive leading coefficient. 
Thus the Veronese subalgebra $B^{(d)}=\bigoplus_{n\geq0}B_{dn}$ has GK-dimension $d$.
Since $B$ is noetherian, we have $\GKdim B=\GKdim B^{(d)}=d$.
By \cite[Corollary~2.2]{SZ}, the order of the pole of $H_B(t)$ at $t=1$ equals $\GKdim B=d$.
Since $\deg p(t)=d$ and $p(0)=1$, we conclude that $p(t)=(1-t)^d$.
\end{proof}

\begin{lem}\label{l:intrinsic}
Let $A$ be a noetherian AS-regular algebra of dimension $d\geq2$ with Hilbert series $H_A(t)=(1-t)^{-d}$,
and let $B$ be a noetherian AS-regular algebra.
Let $F:\qgr A\to\qgr B$ be an equivalence.
Then the following hold.

\begin{enumerate}
\item There is a natural isomorphism $F\kappa_A\cong\kappa_BF$.
\item For every $\mathcal M\in\qgr A$, we have $\rk_B F(\mathcal M)=\rk_A \mathcal M$.
\item For every $\mathcal M\in\qgr A$, $\mathcal M$ is torsion-free if and only if
$F(\mathcal M)$ is torsion-free.
\end{enumerate}
\end{lem}

\begin{proof}
By Lemma~\ref{l:dim-hilbert}, $B$ has dimension $d$
and Hilbert series $H_B(t)=(1-t)^{-d}$.

(1) Write $F$ also for the induced derived equivalence.
By Lemma~\ref{l:semilinear}(3), we have
natural isomorphisms
$F\kappa_A
=FS_A^{-1}[d-1]
\cong S_B^{-1}[d-1]F
=\kappa_BF$.
Restricting to $\qgr A$ gives the required natural isomorphism.

(2) The equality of ranks follows from (1), Lemma~\ref{l:semilinear}(2), and Proposition~\ref{p:crank}.

(3) Since $F$ induces a bijection between the subobjects
of $\mathcal M$ and those of $F(\mathcal M)$, the assertion follows from
the definition of torsion-freeness and (2).
\end{proof}

\section{The Ext-vanishing condition \texorpdfstring{$\eta$}{eta}}

In this section, we consider the case $d=4$ and study torsion-free objects of $\qgr A$ with finite-dimensional first graded cohomology.
In the commutative case, a torsion-free coherent sheaf on $\mathbb P^3$ has this property if and only if it admits a locally free resolution of length at most one \cite[pp.~202--203]{OS}. The existence of such a resolution can in turn be expressed as an Ext-vanishing condition.
Motivated by this observation, we define an analogous Ext-vanishing condition $\eta$ in terms of $\kappa$.
This condition is intrinsic to $\qgr A$, and we prove that
a torsion-free object $\mathcal E\in\qgr A$ satisfies $\eta$ if and only if $\dim_k H^1(\mathcal E)<\infty$.

Throughout this section, we assume that $A$ is a noetherian AS-regular algebra of dimension $4$ with Hilbert series $H_A(t)=(1-t)^{-4}$.
By \cite[Theorem 3.9]{ATV}, $A$ is a domain.
We continue to use the notation and terminology introduced in Section~\ref{s:preliminaries}, specialized to $d=4$.

We now introduce the following Ext-vanishing condition.

\begin{dfn}\label{d:A1}
We say that an object $\mathcal E\in\qgr A$ satisfies
\emph{condition $\eta$} if, for every $\mathcal F\in\qgr A$, we have
\[
\Ext_{\qgr A}^1(\kappa^n\mathcal F,\mathcal E)=0
\qquad\text{for }n\gg0.
\]
\end{dfn}

\begin{lem}\label{l:etaH1}
If $\mathcal E\in\qgr A$ satisfies $\eta$, then $\dim_k H^1(\mathcal E)<\infty$.
\end{lem}

\begin{proof}
Since $\mathcal E$ satisfies $\eta$,
for each $a\in\mathbb Z$ we have
$\Ext_{\qgr A}^1(\kappa^n\mathcal O(a),\mathcal E)=0$ for $n\gg0$.
By \eqref{e:kappaO},
\[
H^1(\mathcal E)_{-a-4n}
=\Ext_{\qgr A}^1(\mathcal O,\mathcal E(-a-4n))
\cong \Ext_{\qgr A}^1(\mathcal O(a+4n),\mathcal E)
\cong \Ext_{\qgr A}^1(\kappa^n\mathcal O(a),\mathcal E)
=0
\]
for $n\gg0$.
Taking a common bound for $a=0,1,2,3$, we obtain
$H^1(\mathcal E)_m=0$ for $m\ll0$.
On the other hand, Serre vanishing implies
$H^1(\mathcal E)_m=0$ for $m\gg0$.
Since $\qgr A$ is Ext-finite, each $H^1(\mathcal E)_m$ is finite-dimensional.
Therefore $\dim_k H^1(\mathcal E)<\infty$.
\end{proof}

We now turn to the converse for torsion-free objects.
With the next section in mind, we construct the two short exact
sequences in Corollary~\ref{c:ses}, which together give a monad.
For related monad descriptions, see \cite[pp.~199--200]{Hor} for vector bundles on $\mathbb P^3$
and \cite[Theorem~5.6]{NS} for sheaves on noncommutative projective planes.
We begin by considering the following extension.

\begin{prop}\label{p:defect}
Let $\mathcal E\in\qgr A$ be torsion-free with $\dim_k H^1(\mathcal E)<\infty$.
Then there exists an exact sequence
\[
0\to \mathcal E\to \mathcal Q\to \mathcal W\to0
\]
in $\qgr A$ such that
\begin{itemize}
\item $\mathcal Q$ is torsion-free with $H^1(\mathcal Q)=0$ and $\projdim_A\omega \mathcal Q\le1$, and 
\item $\mathcal W=\bigoplus_{j=1}^n\mathcal O(c_j)$
for some integers $c_1,\ldots,c_n$.
\end{itemize}
\end{prop}

\begin{proof}
Choose a homogeneous basis $\xi_1,\ldots,\xi_n$ of
$H^1(\mathcal E)$ and integers $c_1,\ldots,c_n$ such that
\[ \xi_j\in H^1(\mathcal E)_{-c_j}
=\Ext_{\qgr A}^1(\mathcal O,\mathcal E(-c_j))
\cong\Ext_{\qgr A}^1(\mathcal O(c_j),\mathcal E).
\]
Set $\mathcal W:=\bigoplus_{j=1}^n\mathcal O(c_j)$.
Let $\xi\in\Ext_{\qgr A}^1(\mathcal W,\mathcal E)$ be the element corresponding to $(\xi_1,\ldots,\xi_n)$
under the natural isomorphism
$\Ext_{\qgr A}^1(\mathcal W,\mathcal E)
\cong
\bigoplus_{j=1}^n
\Ext_{\qgr A}^1(\mathcal O(c_j),\mathcal E)$.
Let
\begin{equation}\label{e:eqn}
0\to \mathcal E\to \mathcal Q\to \mathcal W\to0
\end{equation}
be an extension representing $\xi$.

We first show that $H^1(\mathcal Q)=0$. 
By \eqref{e:stext}, we have $H^1(\mathcal W)=0$.
Applying graded cohomology to \eqref{e:eqn} yields 
\[
H^0(\mathcal W)\xrightarrow{\delta}H^1(\mathcal E)
\to H^1(\mathcal Q)\to 0.
\]
For each $j$, the inclusion $\iota_j: \mathcal O(c_j)\hookrightarrow \mathcal W$ determines a homogeneous element of $H^0(\mathcal W)$ of degree $-c_j$. 
By the construction of $\xi$,  we have $\delta(\iota_j) = \xi_j$.
Since $\xi_1,\ldots,\xi_n$ form a basis of $H^1(\mathcal E)$, the map $\delta$ is surjective.
Hence $H^1(\mathcal Q)=0$.

By Lemmas~\ref{l:tfec} and \ref{l:Obasic}, $\mathcal W$ is torsion-free.
Since $\mathcal E$ is torsion-free, it follows from Lemma~\ref{l:tfec} that $\mathcal Q$ is torsion-free.
We have $\omega \mathcal Q\in\grmod A$ by Proposition~\ref{p:secfg} and
$\projdim_A\omega \mathcal Q\le2$ by Corollary~\ref{c:pd2}. 
Since $\pi\omega \mathcal Q\cong \mathcal Q$ by Lemma~\ref{l:section-lc}, \eqref{e:AZ2} gives
\[
H_{\mathfrak m}^2(\omega \mathcal Q) \cong H^1(\pi \omega \mathcal Q) \cong H^1(\mathcal Q)=0.
\]
Local duality (Theorem~\ref{t:duality}(1)) yields $\Ext_A^2(\omega \mathcal Q,A)=0$.
Hence it follows from Lemma~\ref{l:ext} that $\projdim_A\omega \mathcal Q\le1$.
\end{proof}

\begin{cor}\label{c:ses}
Let $\mathcal E\in\qgr A$ be torsion-free with $\dim_k H^1(\mathcal E)<\infty$.
Then there exist an object $\mathcal K\in\qgr A$ and two exact sequences
\[
0\to \mathcal U\to \mathcal K\to \mathcal E\to0
\quad\text{and}\quad
0\to \mathcal K\to \mathcal V\to \mathcal W\to0
\]
in $\qgr A$ such that $\mathcal U$, $\mathcal V$, and $\mathcal W$ are finite direct sums of objects
$\mathcal O(i)$.
\end{cor}

\begin{proof}
By Proposition~\ref{p:defect}, there exists an exact sequence
\begin{equation}\label{e:eqn2}
0\to \mathcal E\to \mathcal Q\to \mathcal W\to0
\end{equation}
in $\qgr A$, where $\mathcal W$ is a finite direct sum of objects $\mathcal O(i)$, and $\mathcal Q$ is a torsion-free object with $\projdim_A\omega \mathcal Q\le1$.
By Proposition~\ref{p:secfg}, $\omega\mathcal Q \in\grmod A$, so we can take a minimal graded free resolution $0\to U\to V\to \omega\mathcal Q\to0$ in $\grmod A$.
Since $\pi \omega\mathcal Q\cong\mathcal Q$ by Lemma~\ref{l:section-lc}, applying the exact functor $\pi$ to this yields an exact sequence
\begin{equation}\label{e:lvq}
0\to \mathcal U\to \mathcal V\to \mathcal Q\to0
\end{equation}
in $\qgr A$, where $\mathcal U$ and $\mathcal V$ are finite direct sums of objects $\mathcal O(i)$.

Taking the pullback of the epimorphism $\mathcal V\to \mathcal Q$ in \eqref{e:lvq} and the monomorphism $\mathcal E\to \mathcal Q$ in \eqref{e:eqn2},
we obtain
$\mathcal K:=\mathcal V\times_{\mathcal Q}\mathcal E$
and the following commutative diagram with exact rows and columns:
\[
\xymatrix@R=1.2em@C=1.5em{
&& 0 \ar[d] & 0 \ar[d] & \\
0 \ar[r] &
\mathcal U \ar[r] \ar@{=}[d] &
\mathcal K \ar[r] \ar[d] &
\mathcal E \ar[r] \ar[d] &
0 \\
0 \ar[r] &
\mathcal U \ar[r] &
\mathcal V \ar[r] \ar[d] &
\mathcal Q \ar[r] \ar[d] &
0 \\
&&
\mathcal W \ar@{=}[r] \ar[d] &
\mathcal W \ar[d] & \\
&&
0 &
0 &
}
\]
Thus the required exact sequences are obtained.
\end{proof}

\begin{thm}\label{t:eta}
Let $\mathcal E\in\qgr A$ be torsion-free.
Then $\mathcal E$ satisfies $\eta$ if and only if $\dim_k H^1(\mathcal E)<\infty$.
\end{thm}

\begin{proof}
The ``only if'' part has already been proved in Lemma~\ref{l:etaH1}.
Conversely, suppose that $\dim_k H^1(\mathcal E)<\infty$.
By Corollary~\ref{c:ses}, there exist exact sequences
\begin{equation}\label{e:twoex}
0\to \mathcal U\to \mathcal K\to \mathcal E\to0
\quad \text{and} \quad
0\to \mathcal K\to \mathcal V\to \mathcal W\to0
\end{equation}
in $\qgr A$, where $\mathcal U$, $\mathcal V$, and $\mathcal W$ are finite direct sums of objects $\mathcal O(i)$.
Let $\mathcal F\in\qgr A$. By \eqref{e:ns-serre}, we have
\begin{equation*}
\Ext_{\qgr A}^q(\kappa^n\mathcal F,\mathcal U)
=\Ext_{\qgr A}^q(\kappa^n\mathcal F,\mathcal V)
=\Ext_{\qgr A}^q(\kappa^n\mathcal F,\mathcal W)
=0
\quad\text{for } 0\le q\le 2 \text{ and } n\gg0.
\end{equation*}
Applying $\Hom_{\qgr A}(\kappa^n\mathcal F,-)$ to the two
exact sequences in \eqref{e:twoex},
we now obtain
\[
\Ext_{\qgr A}^1(\kappa^n\mathcal F,\mathcal E)
\cong
\Ext_{\qgr A}^1(\kappa^n\mathcal F,\mathcal K)
\cong
\Hom_{\qgr A}(\kappa^n\mathcal F,\mathcal W)
=0
\qquad\text{for }n\gg0.
\]
Therefore $\mathcal E$ satisfies $\eta$.
\end{proof}

The two exact sequences in Corollary~\ref{c:ses} will also be used in the next section to prove that $\chi(\mathcal E,\mathcal E)\leq1$ when $\mathcal E$ is rank-one torsion-free with $\dim_k H^1(\mathcal E)<\infty$.

\section{Rigidity of noncommutative projective spaces of dimension at most three}
In this section, we characterize the objects $\mathcal O(i)$ when $d=4$
using the condition $\eta$ and the self-Euler characteristic.
We use this characterization to prove that, for a
noetherian AS-regular algebra $A$ of dimension $d\leq4$
with Hilbert series $H_A(t)=(1-t)^{-d}$ and a
noetherian AS-regular algebra $B$, an equivalence
$\QGr A\simeq\QGr B$ implies an equivalence
$\GrMod A\simeq\GrMod B$.

\subsection{Characterization of the objects \texorpdfstring{$\mathcal O(i)$}{O(i)}}

Throughout this subsection, we continue to assume that $A$ is a noetherian AS-regular algebra of dimension $4$ with Hilbert series $H_A(t)=(1-t)^{-4}$.

\begin{lem}\label{l:subdegree}
Let $\mathcal U=\bigoplus_{i=1}^m\mathcal O(s_i)$ with $s_1\geq\cdots\geq s_m$,
and let $\mathcal N\subset \mathcal U$ be a subobject of rank $r$.
Then $\deg \mathcal N\leq\sum_{i=1}^r s_i$.
\end{lem}

\begin{proof}
Set $\mathcal U_i=\bigoplus_{j=1}^i\mathcal O(s_j)$ and 
$\mathcal N_i=\mathcal N\cap \mathcal U_i$ for $0\leq i\leq m$, where $\mathcal U_0=\mathcal N_0=0$.
For $1\leq i\leq m$, we have a monomorphism
\[
f:\mathcal N_i/\mathcal N_{i-1}\to \mathcal U_i/\mathcal U_{i-1}
\xrightarrow{\sim} \mathcal O(s_i).
\]
By Lemma~\ref{l:Obasic}, $\mathcal O(s_i)$ is rank-one torsion-free.
Hence, if $\mathcal N_i/\mathcal N_{i-1}\neq0$, then $\mathcal N_i/\mathcal N_{i-1}$ has rank one.
In this case, $\rk(\Coker f)=0$, so $\deg(\Coker f)\ge0$ by Lemma~\ref{l:deg}.
Since $\deg\mathcal O(s_i)=s_i$ by \eqref{e:Orankdeg}, we obtain $\deg(\mathcal N_i/\mathcal N_{i-1})\le s_i$.

Since $\mathcal U_m=\mathcal U$, we have $\mathcal N_m=\mathcal N$, so
$0=\mathcal N_0\subset \mathcal N_1\subset\cdots\subset \mathcal N_m=\mathcal N$
is a filtration of $\mathcal N$. Since every nonzero quotient
$\mathcal N_i/\mathcal N_{i-1}$ has rank one, the additivity of rank shows that exactly $r$ of these quotients are nonzero.
Let $i_1<\cdots<i_r$ be their indices.
Since $\deg(\mathcal N_{i_j}/\mathcal N_{{i_j}-1})\le s_{i_j}$,
the additivity of degree yields
\[
\deg \mathcal N
=\sum_{j=1}^r\deg(\mathcal N_{i_j}/\mathcal N_{i_j-1})
\le\sum_{j=1}^r s_{i_j}
\le\sum_{j=1}^r s_j,
\]
where the last inequality follows from
$s_1\ge\cdots\ge s_m$.
\end{proof}

The following majorization result provides the key numerical input for the characterization.

\begin{prop}\label{p:major}
Let $\mathcal E\in\qgr A$ be rank-one torsion-free with $\deg \mathcal E=0$, and suppose
that there are exact sequences
\[
0\to \mathcal U\to \mathcal K\to \mathcal E\to0
\quad\text{and}\quad
0\to \mathcal K\to \mathcal V\to \mathcal W\to0
\]
in $\qgr A$ such that
$\mathcal U=\bigoplus_{i=1}^{\ell}\mathcal O(a_i)$,
$\mathcal V=\bigoplus_{j=1}^{m}\mathcal O(b_j)$, and
$\mathcal W=\bigoplus_{h=1}^{n}\mathcal O(c_h)$.
Define multisets
\[
\Lambda
= \{a_1,\ldots,a_\ell,c_1,\ldots,c_n,0\},
\qquad
\Lambda'
= \{b_1,\ldots,b_m\}.
\]
Then $|\Lambda|=|\Lambda'|=m$ and
\[
\sum_{x\in\Lambda}x
= \sum_{b\in\Lambda'}b.
\]
Moreover, if $x_1\ge\cdots\ge x_m$ and $b_1\ge\cdots\ge b_m$
are the elements of $\Lambda$ and $\Lambda'$, respectively,
arranged in decreasing order, then
\[
\sum_{j=1}^r x_j
\ge
\sum_{j=1}^r b_j
\qquad \text{for all } 1\le r<m.
\]
Therefore $(x_1,\ldots,x_m)$ majorizes $(b_1,\ldots,b_m)$.
\end{prop}

\begin{proof}
After renumbering, we may assume that
$a_1\ge\cdots\ge a_\ell$, $b_1\ge\cdots\ge b_m$, and $c_1\ge\cdots\ge c_n$.

The additivity of rank in the two exact sequences implies $m=\ell+n+1$.
Hence $|\Lambda|=|\Lambda'|=m$.
Similarly, since $\deg \mathcal E=0$, the additivity of degree gives
$\sum_{j=1}^m b_j
=\sum_{i=1}^{\ell}a_i+\sum_{h=1}^n c_h$.
Thus $\sum_{x\in\Lambda}x
=\sum_{b\in\Lambda'}b$.

Fix $1\le r<m$ and set
$\mathcal V_r:=\bigoplus_{j=1}^r\mathcal O(b_j)\subset \mathcal V$.
Consider the filtration
$0\subset \mathcal U\subset \mathcal K\subset \mathcal V$.
Set
\[
\mathcal U_r:=\mathcal V_r\cap \mathcal U,
\qquad
\mathcal K_r:=\mathcal V_r\cap \mathcal K,
\qquad
\mathcal E_r:=\mathcal K_r/\mathcal U_r,
\qquad
\mathcal W_r:=\mathcal V_r/\mathcal K_r.
\]
Then $\mathcal E_r$ is a subobject of $\mathcal E=\mathcal K/\mathcal U$,
and $\mathcal W_r$ is a subobject of $\mathcal W=\mathcal V/\mathcal K$.
Thus $0\subset \mathcal U_r\subset \mathcal K_r\subset \mathcal V_r$
is a filtration of $\mathcal V_r$.
By the additivity of rank and degree, we have
\[
\rk \mathcal U_r+\rk \mathcal E_r+\rk \mathcal W_r=\rk \mathcal V_r=r
\quad \text{and}\quad
\deg \mathcal U_r+\deg \mathcal E_r+\deg \mathcal W_r
=\deg \mathcal V_r
=\sum_{j=1}^r b_j.
\]

Since $\mathcal E_r\subset \mathcal E$ and $\mathcal E$ is rank-one torsion-free,
either $\mathcal E_r=0$ or $\rk \mathcal E_r=1$.
If $\mathcal E_r\ne0$, then $\mathcal E/\mathcal E_r$ has rank zero,
so $\deg(\mathcal E/\mathcal E_r)\ge0$ by Lemma~\ref{l:deg}.
Since $\deg \mathcal E=0$, we obtain $\deg \mathcal E_r\le0$.
Thus in either case, $\deg \mathcal E_r\le0$.

By Lemma~\ref{l:subdegree}, we have
$\deg \mathcal U_r\le \sum_{i=1}^{\rk \mathcal U_r}a_i$ and
$\deg \mathcal W_r\le \sum_{h=1}^{\rk \mathcal W_r}c_h$.
Since $\deg \mathcal E_r\le0$, it follows that
\[
\sum_{i=1}^{\rk \mathcal U_r}a_i+\sum_{h=1}^{\rk \mathcal W_r}c_h
\ge\deg \mathcal U_r+\deg \mathcal E_r+\deg \mathcal W_r
= \sum_{j=1}^r b_j.
\]
Since $\rk \mathcal U_r+\rk \mathcal E_r+\rk \mathcal W_r=r$ and $\rk \mathcal E_r\in\{0,1\}$,
by adding $0\in\Lambda$ when $\rk \mathcal E_r=1$,
the left-hand side is the sum of $r$ elements of $\Lambda$.
Hence $\sum_{j=1}^r x_j \ge \sum_{j=1}^r b_j$.
Therefore $(x_1,\ldots,x_m)$ majorizes $(b_1,\ldots,b_m)$.
\end{proof}

We will use Proposition~\ref{p:major} via the following special case of Karamata's inequality.

\begin{lem}\label{l:karamata}
Let $x_1\ge\cdots\ge x_m$ and $y_1\ge\cdots\ge y_m$ be real numbers such that
$\sum_{j=1}^m x_j=\sum_{j=1}^m y_j$ and 
$\sum_{j=1}^r x_j\ge\sum_{j=1}^r y_j$  for all $1\le r<m$.
Then
\[
\sum_{j=1}^m x_j^2\ge\sum_{j=1}^m y_j^2.
\]
Moreover, equality holds if and only if
$\{x_1,\ldots,x_m\}=\{y_1,\ldots,y_m\}$
as multisets.
\end{lem}

\begin{proof}
This is Karamata's inequality
\cite[Theorem~108, p.~89]{HLP}, applied to the function $f(t)=t^2$. Since $f''(t)=2>0$, the same theorem shows that equality holds if and only if
$\{x_1,\ldots,x_m\}=\{y_1,\ldots,y_m\}$ as multisets.
\end{proof}

We relate the majorization argument to the self-Euler characteristic in dimension four.

\begin{prop}\label{p:eulerb}
Under the assumptions and notation of Proposition~\ref{p:major},
we have
\[
\chi(\mathcal E,\mathcal E)
=
1-2\Bigl(
\sum_{x\in\Lambda}x^2
-\sum_{b\in\Lambda'}b^2
\Bigr).
\]
In particular, $\chi(\mathcal E,\mathcal E)\le1$, and equality holds if and only if
$\Lambda=\Lambda'$ as multisets.
\end{prop}

\begin{proof}
The two exact sequences imply
\[
[\mathcal E]=[\mathcal V]-[\mathcal U]-[\mathcal W]
=\sum_{j=1}^m[\mathcal O(b_j)]
-\sum_{i=1}^{\ell}[\mathcal O(a_i)]
-\sum_{h=1}^n[\mathcal O(c_h)]
\]
in $K_0(\qgr A)$.
For notational convenience, write
\[
[\mathcal E]=\sum_p\varepsilon_p[\mathcal O(t_p)],
\]
where the $t_p$ are the shifts $b_j$, $a_i$, and $c_h$, counted with
multiplicities, and $\varepsilon_p=1$ for the $b_j$ and $\varepsilon_p=-1$
for the $a_i$ and $c_h$.

Since $\rk \mathcal E=1$ and $\deg \mathcal E=0$, we have
$\sum_p\varepsilon_p=1$ and $\sum_p\varepsilon_pt_p=0$.
By \eqref{e:chiO}, it follows that
\[
\chi(\mathcal E,\mathcal E)
=
\sum_{p,q}\varepsilon_p\varepsilon_q C_4(t_q-t_p)
=
\sum_{p,q}\varepsilon_p\varepsilon_q
\Bigl(1+\frac{11}{6}(t_q-t_p)+(t_q-t_p)^2+\frac16(t_q-t_p)^3 \Bigr)
.
\]
Since $\sum_{p,q}\varepsilon_p\varepsilon_q(t_q-t_p)=
\sum_{p,q}\varepsilon_p\varepsilon_q(t_q-t_p)^3=0$
by symmetry in $p$ and $q$, we have
\begin{align*}
\chi(\mathcal E,\mathcal E)
&=
1+\sum_{p,q}\varepsilon_p\varepsilon_q(t_q-t_p)^2
=
1+\sum_{p,q}\varepsilon_p\varepsilon_q t_q^2
-2\sum_{p,q}\varepsilon_p\varepsilon_q t_pt_q
+\sum_{p,q}\varepsilon_p\varepsilon_q t_p^2\\
&=
1+\Bigl(\sum_p\varepsilon_p\Bigr)
\Bigl(\sum_q\varepsilon_qt_q^2\Bigr)
-2\Bigl(\sum_p\varepsilon_pt_p\Bigr)
\Bigl(\sum_q\varepsilon_qt_q\Bigr)
+\Bigl(\sum_p\varepsilon_pt_p^2\Bigr)
\Bigl(\sum_q\varepsilon_q\Bigr)
=1+2\sum_p\varepsilon_pt_p^2,
\end{align*}
where the last equality follows from $\sum_p\varepsilon_p=1$ and $\sum_p\varepsilon_pt_p=0$.
Thus we arrive at
\[
\chi(\mathcal E,\mathcal E)
=
1+2\biggl(
\sum_{j=1}^m b_j^2
-\sum_{i=1}^{\ell}a_i^2
-\sum_{h=1}^n c_h^2
\biggr)
=
1-2\Bigl(
\sum_{x\in\Lambda}x^2
-\sum_{b\in\Lambda'}b^2
\Bigr).
\]

By Proposition~\ref{p:major} and Lemma~\ref{l:karamata}, we have
$\sum_{x\in\Lambda}x^2
\ge
\sum_{b\in\Lambda'}b^2$,
and hence $\chi(\mathcal E,\mathcal E)\le1$.
Moreover, $\chi(\mathcal E,\mathcal E)=1$ if and only if
$\Lambda=\Lambda'$ as multisets by Lemma~\ref{l:karamata}.
\end{proof}

We use the above proposition to prove the following theorem.

\begin{thm}\label{t:char}
Let $\mathcal E\in\qgr A$ be rank-one torsion-free with
$\dim_k H^1(\mathcal E)<\infty$. Then $\chi(\mathcal E,\mathcal E)\le1$.
Moreover, $\chi(\mathcal E,\mathcal E)=1$ if and only if $\mathcal E\cong\mathcal O(i)$ for some $i\in\mathbb Z$.
\end{thm}

\begin{proof}
Set $e=\deg \mathcal E$. Replacing $\mathcal E$ by $\mathcal E(-e)$ preserves rank, torsion-freeness, and the finite-dimensionality of $H^1(\mathcal E)$.
Moreover, $\chi(\mathcal E(-e),\mathcal E(-e))=\chi(\mathcal E,\mathcal E)$.
Since $\deg \mathcal E(-e)=0$, we may assume without loss of generality that $\deg \mathcal E=0$.

By Corollary~\ref{c:ses}, there exist exact sequences
\[
0\to \mathcal U\to \mathcal K\to \mathcal E\to0
\quad\text{and}\quad
0\to \mathcal K\to \mathcal V\to \mathcal W\to0
\]
in $\qgr A$ such that
$\mathcal U=\bigoplus_{i=1}^{\ell}\mathcal O(a_i)$,
$\mathcal V=\bigoplus_{j=1}^{m}\mathcal O(b_j)$, and
$\mathcal W=\bigoplus_{h=1}^{n}\mathcal O(c_h)$.
By Proposition~\ref{p:eulerb}, we have $\chi(\mathcal E,\mathcal E)\le1$.

Suppose that $\chi(\mathcal E,\mathcal E)=1$. By the equality condition in
Proposition~\ref{p:eulerb}, it follows that
$\{a_1,\ldots,a_\ell,c_1,\ldots,c_n,0\}=\{b_1,\ldots,b_m\}$ as multisets.
Therefore
\[
\mathcal V\cong \mathcal U\oplus \mathcal W\oplus\mathcal O.
\]
By \eqref{e:stext}, we have
$\Ext_{\qgr A}^1(\mathcal O,\mathcal U)=0$.
Applying $\Hom_{\qgr A}(\mathcal O,-)$ to the two exact sequences, we obtain
\begin{align*}
\dim_k\Hom_{\qgr A}(\mathcal O,\mathcal E)
&=\dim_k\Hom_{\qgr A}(\mathcal O,\mathcal K)
-\dim_k\Hom_{\qgr A}(\mathcal O,\mathcal U)\\
&\geq
\dim_k\Hom_{\qgr A}(\mathcal O,\mathcal V)
-\dim_k\Hom_{\qgr A}(\mathcal O,\mathcal W)
-\dim_k\Hom_{\qgr A}(\mathcal O,\mathcal U)\\
&\overset{(\dagger)}{=}\dim_k\Hom_{\qgr A}(\mathcal O,\mathcal O)=1,
\end{align*}
where $(\dagger)$ follows from
$\mathcal V\cong\mathcal U\oplus\mathcal W\oplus\mathcal O$.

Thus there exists a nonzero morphism $f:\mathcal O\to \mathcal E$.
By Lemma~\ref{l:tfone}, the morphism $f$ is a monomorphism.
Let $\mathcal C=\Coker f$. By the additivity of the Hilbert polynomial in the
two exact sequences, we have $P_{\mathcal E}=P_{\mathcal V}-P_{\mathcal U}-P_{\mathcal W}$.
Since $\mathcal V\cong \mathcal U\oplus \mathcal W\oplus\mathcal O$,
we have $P_{\mathcal O}=P_{\mathcal V}-P_{\mathcal U}-P_{\mathcal W}$.
Hence $P_{\mathcal C}=P_{\mathcal E}-P_{\mathcal O}=0$.
Lemma~\ref{l:HP} yields $\mathcal C=0$, and therefore $\mathcal E\cong\mathcal O$.

Conversely, if $\mathcal E\cong\mathcal O(i)$ for some $i\in\mathbb Z$, then
$\chi(\mathcal E,\mathcal E)=1$ by \eqref{e:chiOn}.
\end{proof}

We now obtain the desired intrinsic characterization of the objects $\mathcal O(i)$.

\begin{thm}\label{t:main}
Let $\mathcal E\in\qgr A$. Then $\mathcal E\cong\mathcal O(i)$ for some $i\in\mathbb Z$
if and only if $\mathcal E$ is rank-one torsion-free,
$\mathcal E$ satisfies $\eta$, and $\chi(\mathcal E,\mathcal E)=1$.
\end{thm}

\begin{proof}
Suppose first that $\mathcal E\cong\mathcal O(i)$ for some $i\in\mathbb Z$.
By Lemma~\ref{l:Obasic}, $\mathcal E$ is rank-one torsion-free and $\chi(\mathcal E,\mathcal E)=1$.
Furthermore, $\mathcal E$ satisfies $\eta$ by \eqref{e:ns-serre}.

Conversely, suppose that $\mathcal E$ is rank-one torsion-free, $\mathcal E$ satisfies $\eta$, and $\chi(\mathcal E,\mathcal E)=1$.
By Theorem~\ref{t:eta}, we have $\dim_k H^1(\mathcal E)<\infty$.
Hence Theorem~\ref{t:char} implies that $\mathcal E\cong\mathcal O(i)$ for some $i\in\mathbb Z$.
\end{proof}

\subsection{Rigidity results}

Combining Theorem~\ref{t:main} with Proposition~\ref{p:lowdim},
we obtain rigidity results for AS-regular algebras of dimension at most four.
We first show that the sequence $(\mathcal O(i))_{i\in\mathbb Z}$
is determined up to a common shift by the abelian category $\qgr A$.

\begin{thm}\label{t:intrinsic-O}
Let $A$ be a noetherian AS-regular algebra of dimension $d\leq4$ with Hilbert series $H_A(t)=(1-t)^{-d}$,
and let $B$ be a noetherian AS-regular algebra.
For every equivalence $F:\qgr A\to\qgr B$, there exists an integer $c$ such that
\[
F(\mathcal O_A(i))\cong\mathcal O_B(i+c)
\qquad\text{for every }i\in\mathbb Z.
\]
\end{thm}

\begin{proof}
By Lemma~\ref{l:dim-hilbert}, $B$ has dimension $d$ and Hilbert series $H_B(t)=(1-t)^{-d}$.
The assertion is clear for $d=0,1$, so we assume $2\leq d\leq4$.
By \cite[Theorem~3.9]{ATV}, both $A$ and $B$ are domains.

By Lemmas~\ref{l:semilinear}(2)~and~\ref{l:intrinsic},
the functor $F$ preserves rank, torsion-freeness, the Euler form, and $\kappa$.
If $d=4$, it therefore also preserves condition $\eta$.
By Proposition~\ref{p:lowdim} for $d=2,3$ and Theorem~\ref{t:main} for $d=4$,
there is a map $f:\mathbb Z\to\mathbb Z$ such that
$F(\mathcal O_A(i))\cong\mathcal O_B(f(i))$
for all $i\in\mathbb Z$.

By \eqref{e:stext} and Lemma~\ref{l:semilinear}(1), for every $i\in\mathbb Z$, we have
\begin{align*}
d&=\dim_k\Hom_{\qgr A}(\mathcal O_A(i),\mathcal O_A(i+1))\\
&=\dim_k\Hom_{\qgr B}(\mathcal O_B(f(i)),\mathcal O_B(f(i+1)))
=\dim_k B_{f(i+1)-f(i)}.
\end{align*}
Since $H_B(t)=(1-t)^{-d}$ and $d\geq2$,
we have $\dim_k B_m=d$ only when $m=1$.
Hence $f(i+1)-f(i)=1$ for every $i\in\mathbb Z$.
Thus $f(i)=i+c$, where $c:=f(0)$.
\end{proof}

The following result is obtained from Zhang's theory of twisting systems \cite{Zh}.

\begin{prop}\label{p:reconst}
Let $A$ be a noetherian AS-regular algebra of dimension $d\geq2$ with Hilbert series $H_A(t)=(1-t)^{-d}$,
and let $B$ be a noetherian AS-regular algebra.
Suppose that there are an equivalence
$F:\qgr A\to\qgr B$ and an integer $c$ such that
$F(\mathcal O_A(i))\cong\mathcal O_B(i+c)$ for every $i\in\mathbb Z$.
Then $A$ is isomorphic to a Zhang twist of $B$ as a graded ring.
If $F$ is $k$-linear, the isomorphism can be chosen to be an isomorphism of graded $k$-algebras.
\end{prop}

\begin{proof}
By Lemma~\ref{l:dim-hilbert}, $B$ has dimension $d$
and Hilbert series $H_B(t)=(1-t)^{-d}$.

Replacing $F$ by $(-c)\circ F$, we may assume that
$F(\mathcal O_A(i))\cong\mathcal O_B(i)$
for every $i\in\mathbb Z$.
By \eqref{e:stext}, the canonical maps
\[
A\to H_A^0(\mathcal O_A)
\quad\text{and}\quad
B\to H_B^0(\mathcal O_B)
\]
are isomorphisms of graded $k$-algebras,
where multiplication on the right is induced by composition
and grading shifts.
Since $F$ is additive, \cite[Theorem~3.3]{Zh},
applied over $\mathbb Z$, gives the required isomorphism of graded rings.
If $F$ is $k$-linear, the same theorem applies over $k$
and gives an isomorphism of graded $k$-algebras.
\end{proof}

Combining Theorem~\ref{t:intrinsic-O} with Proposition~\ref{p:reconst}, we obtain our main rigidity theorem.
For a corresponding result for noncommutative projective planes, see \cite[Section~11.2]{SvdB} and
\cite[Corollary~A.10]{AOU}.

\begin{thm}\label{t:rigidity}
Let $A$ be a noetherian AS-regular algebra of dimension $d\leq4$ with Hilbert series $H_A(t)=(1-t)^{-d}$,
and let $B$ be a noetherian AS-regular algebra.
Then the following are equivalent.
\begin{enumerate}
\item $\GrMod A\simeq\GrMod B$.
\item $(\QGr A,\mathcal O_A)\simeq
       (\QGr B,\mathcal O_B)$.
\item $\QGr A\simeq\QGr B$.
\item $\qgr A\simeq\qgr B$.
\item $A$ is isomorphic to a Zhang twist of $B$ as a graded ring.
\end{enumerate}
These conditions remain equivalent when the equivalences in \textup{(1)--(4)} are $k$-linear and the isomorphism in \textup{(5)} is an isomorphism of graded $k$-algebras.
\end{thm}

\begin{proof}
The implications $(1)\Rightarrow(2)\Rightarrow(3)$ follow from \eqref{e:GtQ}.
The implication $(3)\Rightarrow(4)$ follows by restricting to the full subcategories of noetherian objects.
Suppose that $(4)$ holds, and let $F:\qgr A\to\qgr B$ be an equivalence.
By Lemma~\ref{l:dim-hilbert}, $B$ has dimension $d$ and Hilbert series $H_B(t)=(1-t)^{-d}$.
If $d=0$, then $A\cong B\cong k$, and if $d=1$, then $A\cong B\cong k[x]$.
In either case, (5) holds.
For $d\geq2$, Theorem~\ref{t:intrinsic-O} and
Proposition~\ref{p:reconst} imply (5).
If (5) holds, then \cite[Theorem~3.1]{Zh} gives an equivalence $\GrMod A\simeq\GrMod B$.

The $k$-linear case follows in the same way.
\end{proof}

We conclude this section with a simple example of Theorem~\ref{t:rigidity}.
We first recall a fact about Zhang twists.
Let $C$ be a connected graded algebra generated by the
finite-dimensional nonzero vector space $V=C_1$, and set
$R_C:=\Ker(V\otimes V\to C_2)$.
Following \cite[Section~3]{ATV1}, let
$\Gamma_2(C):=\mathcal V(R_C)
\subset \mathbb P(V^*)\times\mathbb P(V^*)$
and let $X_C:=(\operatorname{pr}_1\Gamma_2(C))_{\mathrm{red}}$
be its reduced closed image under the first projection.
Let $\theta=(\theta_i)_{i\in\mathbb Z}$ be a twisting
system of $C$, and let $C^\theta$ be the corresponding
Zhang twist. Put $\tau:=\theta_1|_V$.
Then $R_{C^\theta}
=(\operatorname{id}_V\otimes\tau^{-1})(R_C)$,
and hence $X_{C^\theta}=X_C$.

Thus, by \cite[Theorem~3.5]{Zh}, if $C'$ is another such
algebra and $\GrMod C$ and $\GrMod C'$ are $k$-linearly
equivalent, then there exists a projective isomorphism
$\varphi:\mathbb P(V^*) \to \mathbb P((C'_1)^*)$
such that
\begin{equation}\label{e:Ga2}
\varphi(X_C)=X_{C'}.
\end{equation}

\begin{ex}\label{ex:central-four}
Assume that $k$ is algebraically closed of characteristic zero.
For $q\in k^\times$, let $A_q$ be the graded algebra generated by
$x,y,z,w$ of degree one with defining relations
\[
xy-yx,\quad xz-zx,\quad yz-zy-x^2+(q-1)xy,\quad
xw-qwx,\quad yw-qwy,\quad zw-qwz.
\]
One can check that $A_q\cong k[x,y][z;\delta_q][w;\sigma_q]$,
where $\delta_q(x)=0$, $\delta_q(y)=-x^2+(q-1)xy$, and $\sigma_q(u)=q^{-1}u$ for $u=x,y,z$.
Hence $A_q$ is a noetherian AS-regular algebra of dimension $4$
with Hilbert series $H_{A_q}(t)=(1-t)^{-4}$.
We show that the categories $\QGr A_q$ fall into exactly two
$k$-linear equivalence classes, represented by $\QGr A_1$ and $\QGr A_2$.

If $q\ne1$, let $\tau\in\GrAut(A_2)$ be defined by
$\tau(x)=x$, $\tau(y)=y$, $\tau(z)=z$, and $\tau(w)=(q/2)w$.
Let $A_2^\tau$ be the Zhang twist of $A_2$ by $(\tau^i)_{i\in\mathbb Z}$.
Then we have a graded $k$-algebra isomorphism $A_q\to A_2^\tau$
given by
\[
x\mapsto x,\qquad
y\mapsto(q-1)^{-1}y,\qquad
z\mapsto(q-1)z,\qquad
w\mapsto w.
\]
By \cite[Theorem~3.1]{Zh}, we obtain a $k$-linear equivalence
$\GrMod A_q\simeq\GrMod A_2$, and hence $\QGr A_q\simeq\QGr A_2$.

It remains to show that $\QGr A_1$ and $\QGr A_2$
are not $k$-linearly equivalent.
By a direct computation, we have
\[
X_{A_q}
=(\operatorname{pr}_1\Gamma_2(A_q))_{\mathrm{red}}
=\mathcal V(x(x-(q-1)y))_{\mathrm{red}}
\subset\mathbb P^3.
\]
In particular, $X_{A_1}=\mathcal V(x)$ and
$X_{A_2}=\mathcal V(x)\cup\mathcal V(x-y)$.
The former is irreducible and the latter is reducible,
so they are not projectively equivalent.
By \eqref{e:Ga2}, $\GrMod A_1$ and $\GrMod A_2$ are not $k$-linearly equivalent.
The assertion follows from Theorem~\ref{t:rigidity}.

For comparison, the polynomial ring $S=k[x,y,z,w]$ has $X_S=\mathbb P^3$.
The same argument shows that, for every $q\in k^\times$,
$\QGr A_q$ is not $k$-linearly equivalent to
$\QGr S\simeq\operatorname{\mathsf{QCoh}}(\mathbb P^3)$.
\end{ex}

\section{Rigidity in higher dimensions}

In this section, we extend Theorems~\ref{t:intrinsic-O} and~\ref{t:rigidity} to higher dimensions.
To this end, we prove a higher-dimensional analogue of Theorem~\ref{t:main} by reducing to dimension four along a regular normal sequence of degree one.

Let $A$ be a noetherian AS-regular algebra of dimension
$d\geq4$ with Hilbert series $H_A(t)=(1-t)^{-d}$.
Motivated by the discriminant of coherent sheaves, we introduce the following numerical invariant; see \cite[Section~3.4]{HL}
for the classical definition.
For $\mathcal M=\pi M \in\qgr A$, we define
\[
\Delta(\mathcal M)
:=(q_M'(1))^2-q_M(1)\bigl(q_M''(1)+q_M'(1)\bigr).
\]
This is independent of the choice of $M$ by the same argument as for rank and degree.

\begin{prop}\label{p:ns-delta}
Let $C_d(z)$ be as in \eqref{e:Cd}.
For $\mathcal M\in\qgr A$, let $\Phi_{\mathcal M}(z)$ be the polynomial
defined in Proposition~\ref{p:crank}.
Then the following hold.
\begin{enumerate}
\item
The coefficient of $z^{d-3}$ in
$(\rk \mathcal M)^2C_d(dz)-\Phi_{\mathcal M}(z)$ is
\[
\frac{d^{d-3}}{(d-3)!}\Delta(\mathcal M).
\]
When $d=4$, we also have
\begin{equation}\label{e:ns-delta-four}
\chi(\mathcal M,\mathcal M)
=(\rk \mathcal M)^2-2\Delta(\mathcal M).
\end{equation}
\item
If $B$ is a noetherian AS-regular algebra and
$F\colon \qgr A\to\qgr B$ is an equivalence, then
$\Delta_A(\mathcal M)=\Delta_B(F(\mathcal M))$.
\end{enumerate}
\end{prop}

\begin{proof}
(1) Let $q_M(t)=\sum_a e_at^a$.
Set $r=\rk \mathcal M=\sum_a e_a$.
By the proof of Proposition~\ref{p:crank}, we have
\[
\Phi_{\mathcal M}(z)=\sum_{a,b}e_ae_bC_d(dz+a-b).
\]
For every odd integer $j\geq1$, symmetry in $a$ and $b$ gives
$\sum_{a,b}e_ae_b(a-b)^j=0$.
Moreover, since
$\Delta(\mathcal M)=(\sum_a ae_a)^2-(\sum_a e_a)(\sum_a a^2e_a)$,
we have
\[
\sum_{a,b}e_ae_b(a-b)^2
=2\Bigl(\sum_a e_a\Bigr)\Bigl(\sum_a a^2e_a\Bigr)-2\Bigl(\sum_a ae_a\Bigr)^2
=-2\Delta(\mathcal M).
\]
Since $C_d$ has degree $d-1$, we have $C_d(u+h) =\sum_{j=0}^{d-1}\mfrac{C_d^{(j)}(u)}{j!}h^j$,
so we obtain
\begin{align}\label{e:detexp}
&\Phi_{\mathcal M}(z)
=\sum_{j=0}^{d-1}\frac{C_d^{(j)}(dz)}{j!}
  \sum_{a,b}e_ae_b(a-b)^j \notag \\
&=C_d(dz)\sum_{a,b}e_ae_b
+\frac{C_d''(dz)}{2}\sum_{a,b}e_ae_b(a-b)^2
+\sum_{j=4}^{d-1}\frac{C_d^{(j)}(dz)}{j!}\sum_{a,b}e_ae_b(a-b)^j \notag \\
&=r^2C_d(dz)-\Delta(\mathcal M)C_d''(dz)+R_{\mathcal M}(z) \qquad 
\Bigl(R_{\mathcal M}(z):=\sum_{j=4}^{d-1}\frac{C_d^{(j)}(dz)}{j!}\sum_{a,b}e_ae_b(a-b)^j\Bigr).
\end{align}
In particular, $R_{\mathcal M}=0$ if $d=4$, and $\deg R_{\mathcal M}\leq d-5$ if $d\geq5$.
Moreover, $r^2C_d(dz)-\Phi_{\mathcal M}(z)$ has degree at most $d-3$
by \eqref{e:detexp}.
Since $C_d(z)$ has leading term $\mfrac{1}{(d-1)!}z^{d-1}$,
we see that the coefficient of $z^{d-3}$ in $\Delta(\mathcal M)C_d''(dz)$ is
$\mfrac{d^{d-3}}{(d-3)!}\Delta(\mathcal M)$.
Since $R_{\mathcal M}$ has no term of degree $d-3$, this is also the coefficient of $z^{d-3}$ in
$r^2C_d(dz)-\Phi_{\mathcal M}(z)$.

When $d=4$, we have $R_{\mathcal M}=0$, $C_4(0)=1$, and $C_4''(0)=2$.
Setting $z=0$ in \eqref{e:detexp}, we obtain
$\chi(\mathcal M,\mathcal M)=\Phi_{\mathcal M}(0)=r^2-2\Delta(\mathcal M)$,
as required.

(2) 
By Lemma~\ref{l:dim-hilbert}, $A$ and $B$ have the same global dimension and Hilbert series.
By Lemmas~\ref{l:semilinear}(2) and~\ref{l:intrinsic}(1),(2),
$F$ preserves the Euler form, $\kappa$, and rank,
so $\Phi_{\mathcal M}(z)=\Phi_{F(\mathcal M)}(z)$.
By (1), we obtain  $\Delta_A(\mathcal M)=\Delta_B(F(\mathcal M))$.
\end{proof}

Applying Proposition~\ref{p:ns-delta}(2) to the grading shift, we obtain
$\Delta(\mathcal M(n))=\Delta(\mathcal M)$ for every $n\in\mathbb Z$.
In particular, $\Delta(\mathcal O(n))=0$ since $q_A(t)=1$.

Note that when $d=4$ and $\rk\mathcal E=1$, it follows from \eqref{e:ns-delta-four} that $\chi(\mathcal E,\mathcal E)=1$
if and only if $\Delta(\mathcal E)=0$.
The advantage of using $\Delta$ is that its value is preserved under restriction to a normal section, as we will see in Lemma~\ref{l:ns-res}.

We next give a cohomological criterion for torsion-freeness.

\begin{lem}\label{l:ns-ref}
Assume that $A$ is a domain. Let $\mathcal M\in\qgr A$.
If $H^i(\mathcal M)_n=0$ for $0\leq i\leq d-2$ and $n\ll0$,
then $\mathcal M$ is torsion-free.
\end{lem}

\begin{proof}
Set $P:=\bigoplus_{j=0}^{d-1}\mathcal O(j)$ and
$\Lambda:=\operatorname{End}_{\qgr A}(P)$.
By \cite[Theorem~4.14]{MM}, the functor
\[
G:=\mathbf R\!\Hom_{\qgr A}(P,-):
\D^b(\qgr A) \to \D^b(\mod \Lambda)
\]
is an equivalence.
Choose $n$ sufficiently negative that $H^i(\mathcal M)_m=0$
for all $m\leq n$ and $0\leq i\leq d-2$. Then we have
\[
\Ext_{\qgr A}^i(P,\mathcal M(n))
\cong \bigoplus_{j=0}^{d-1} H^i(\mathcal M)_{n-j}
=0
\]
for every $0\leq i\leq d-2$.
Thus $G(\mathcal M(n))$ lies in $\D^{\geq d-1}(\mod \Lambda)$.

Since $A$ is a domain, $\kappa^{-1}P\cong
\bigoplus_{j=0}^{d-1}\mathcal O(j-d)$ is torsion-free.
Hence, for every $\mathcal T\in\qgr A$ of rank zero,
Serre duality implies
\[
\Ext_{\qgr A}^{d-1}(P,\mathcal T)
\cong \Hom_{\qgr A}(\mathcal T,\kappa^{-1}P)^*=0.
\]
Since $\gldim(\qgr A)=d-1$, it follows that
$G(\mathcal T)$ lies in $\D^{\leq d-2}(\mod \Lambda)$.
By the orthogonality of the standard $t$-structure, we obtain
$\Hom_{\qgr A}(\mathcal T,\mathcal M(n))=0$.
Thus $\mathcal M(n)$ is torsion-free, and hence so is $\mathcal M$.
\end{proof}

A sequence $x_1,\ldots,x_r$ of elements of $A$ is called a \emph{regular normal sequence} of degree one if,
for each $1\leq j\leq r$, the element $x_j$ is homogeneous of degree one and its image in $A/(x_1,\ldots,x_{j-1})$ is normal and is a non-zero-divisor on both sides.

If $d\geq5$ and $A$ admits a regular normal sequence $x_1,\ldots,x_{d-4}$ of degree one, then we set
\[
A^{[0]}:=A
\quad\text{and}\quad
A^{[j]}:=A/(x_1,\ldots,x_j)
\quad\text{for }1\leq j\leq d-4.
\]

\begin{prop}\label{p:ns-quot}
Suppose that $d\geq5$ and $A$ admits a regular normal sequence
$x_1,\ldots,x_{d-4}$ of degree one.
For every $0\leq j\leq d-4$, the algebra $A^{[j]}$
is a noetherian AS-regular domain of dimension $d-j$
with Hilbert series $H_{A^{[j]}}(t)=(1-t)^{-(d-j)}$.
\end{prop}

\begin{proof}
Clearly each $A^{[j]}$ is noetherian. Regularity of the sequence implies
\[
H_{A^{[j]}}(t)=(1-t)^jH_A(t)=(1-t)^{-(d-j)}.
\]
By \cite[Lemma~1.1]{RZ} and  \cite[Remark~6.1(3)]{Lev},
each $A^{[j]}$ is AS-regular of dimension $d-j$.

In particular, $\operatorname{gldim}A^{[d-4]} =4$,
so $A^{[d-4]}$ is a domain by \cite[Theorem 3.9]{ATV}.
Applying \cite[Proposition~3.5(b)]{Lev} successively,
we conclude that every $A^{[j]}$ is a domain.
\end{proof}

Suppose that $A$ has a regular normal element $x\in A_1$, and set $B:=A/(x)$.
Viewing graded $B$-modules as $A$-modules induces an exact functor $i_*:\QGr B\to\QGr A$, given by $i_*(\pi_BN)\cong\pi_AN$,
which restricts to $i_*:\qgr B\to\qgr A$.

\begin{lem}\label{l:ns-coh}
Suppose that $x\in A_1$ is a regular normal element,
and set $B:=A/(x)$.
For every $\mathcal N\in\qgr B$, there are natural isomorphisms
\begin{equation}\label{e:ns-cohomology}
\omega_A(i_*\mathcal N)\cong\omega_B \mathcal N
\quad\text{and}\quad
H_A^q(i_*\mathcal N)\cong H_B^q(\mathcal N)
\quad\text{for every }q\geq1.
\end{equation}
\end{lem}

\begin{proof}
By \cite[Lemma~4.15]{YZ}, for every $L\in\GrMod B$,
there are natural isomorphisms
\begin{equation}\label{e:loc}
H_{\mathfrak m_A}^q(L)
\cong H_{\mathfrak m_B}^q(L)
\qquad\text{for every }q\geq0.
\end{equation}

By Lemma~\ref{l:section-lc}, we have $H_{\mathfrak m_B}^0(\omega_B \mathcal N)=H_{\mathfrak m_B}^1(\omega_B \mathcal N)=0$.
By \eqref{e:loc}, we obtain $H_{\mathfrak m_A}^0(\omega_B \mathcal N)
=H_{\mathfrak m_A}^1(\omega_B \mathcal N)=0$.
Since
$\pi_A(\omega_B \mathcal N)\cong i_*(\pi_B\omega_B \mathcal N)\cong i_*\mathcal N$,
it follows from \eqref{e:AZ1} that
$\omega_B \mathcal N\xrightarrow{\sim}\omega_A\pi_A(\omega_B \mathcal N)
\cong\omega_A(i_*\mathcal N)$.

For $q\geq1$, \eqref{e:AZ2} and \eqref{e:loc} give
$H_A^q(i_*\mathcal N)
\cong H_{\mathfrak m_A}^{q+1}(N)
\cong H_{\mathfrak m_B}^{q+1}(N)
\cong H_B^q(\mathcal N)$,
as desired.
\end{proof}

\begin{lem}\label{l:ns-res}
Assume that $d\geq5$ and that $A$ is a domain.
Let $x\in A_1$ be a regular normal element such that $B:=A/(x)$ is an AS-regular domain of dimension $d-1$.
Let $\mathcal E\in\qgr A$ be torsion-free and suppose that $\dim_k H_A^i(\mathcal E)<\infty$ for $1\leq i\leq d-2$.
Set $E:=\omega_A\mathcal E$, $\overline E:=E/Ex$, and $\overline{\mathcal E}:=\pi_B\overline E$.
Then $\overline{\mathcal E}$ is torsion-free with $\dim_k H_B^i(\overline{\mathcal E})<\infty$
for $1\leq i\leq d-3$ and
\[
\rk_B\overline{\mathcal E}=\rk_A \mathcal E, \qquad
\deg_B\overline{\mathcal E}=\deg_A \mathcal E, \qquad
\Delta_B(\overline{\mathcal E})=\Delta_A(\mathcal E).
\]
\end{lem}

\begin{proof}
By Proposition~\ref{p:secfg}, $E$ embeds into
a finite direct sum of shifts of $A$. Hence $H_A^0(\mathcal E)_n=0$
for $n\ll0$, and right multiplication by $x$ is injective on $E$.
Let $\sigma\in\GrAut(A)$ be the normalizing automorphism of $x$ determined by
\begin{equation}\label{e:ns-normalizing}
xa=\sigma(a)x
\quad\text{for every }a\in A.
\end{equation}
Then we have an exact sequence
\begin{equation}\label{e:ns-module-restriction}
0\to E_\sigma(-1)\xrightarrow{\,\cdot x\,}E
\to\overline E\to0
\end{equation}
in $\grmod A$. Applying $\pi_A$, we obtain
\begin{equation}\label{e:ns-object-restriction}
0\to \mathcal E_\sigma(-1)\to \mathcal E\to i_*\overline{\mathcal E}\to0
\end{equation}
in $\qgr A$.
The associated cohomology sequence and
\eqref{e:ns-cohomology} give
\begin{equation}\label{e:Ecoh}
H_A^i(\mathcal E)\to H_B^i(\overline{\mathcal E})\to H_A^{i+1}(\mathcal E_\sigma(-1)).
\end{equation}
For every $q\geq0$ and $n\in\mathbb Z$, we have
\begin{align}\label{e:Etwist}
H_A^q(\mathcal E_\sigma(-1))_n
&=\Ext_{\qgr A}^q(\mathcal O_A,\mathcal E_\sigma(n-1))\cong\Ext_{\qgr A}^q
((\mathcal O_A)_\sigma,(\mathcal E(n-1))_\sigma) \notag \\
&\cong\Ext_{\qgr A}^q(\mathcal O_A,\mathcal E(n-1))
=H_A^q(\mathcal E)_{n-1}
\end{align}
as $k$-vector spaces, so we obtain $\dim_k H_A^{i+1}(\mathcal E_\sigma(-1))=\dim_k H_A^{i+1}(\mathcal E)<\infty$ for $0\leq i\leq d-3$.
Thus \eqref{e:Ecoh} implies $\dim_k H_B^i(\overline{\mathcal E})<\infty$ for $1\leq i\leq d-3$.

Taking $i=0$ in \eqref{e:Ecoh} and using \eqref{e:Etwist}, we obtain an exact sequence $H_A^0(\mathcal E)_n
\to H_B^0(\overline{\mathcal E})_n
\to H_A^1(\mathcal E)_{n-1}$.
The first term vanishes for $n\ll0$, and so does the last term since $H_A^1(\mathcal E)$ is finite-dimensional.
Hence $H_B^0(\overline{\mathcal E})_n=0$ for $n\ll0$.
Since $B$ is a domain with Hilbert series
$H_B(t)=(1-t)H_A(t)=(1-t)^{-(d-1)}$,
Lemma~\ref{l:ns-ref} shows that $\overline{\mathcal E}$ is torsion-free.

Finally, $H_{\overline E}(t)=(1-t)H_E(t)$ by \eqref{e:ns-module-restriction}.
Thus
\[
q_{\overline E_B}(t)
=(1-t)^{d-1}H_{\overline E}(t)
=(1-t)^dH_E(t)
=q_{E_A}(t).
\]
Hence the equalities of rank, degree, and $\Delta$ follow from their definitions.
\end{proof}

The next lemma lifts a direct sum of standard objects from a normal section.
For a related splitting criterion for reflexive sheaves on projective space, see \cite[Theorem~0.2]{AY}.

\begin{lem}\label{l:ns-lift}
Assume that $d\geq5$ and that $A$ is a domain.
Let $x\in A_1$ be a regular normal element such that
$B:=A/(x)$ is an AS-regular algebra of dimension $d-1$.
Let $\mathcal E\in\qgr A$ be torsion-free with
$\dim_k H_A^1(\mathcal E)<\infty$.
Set $E:=\omega_A\mathcal E$, $\overline E:=E/Ex$, and
$\overline{\mathcal E}:=\pi_B\overline E$.
If $\overline{\mathcal E}\cong\bigoplus_{j=1}^s\mathcal O_B(a_j)$
for some integers $a_1,\ldots,a_s$, then
$\mathcal E\cong\bigoplus_{j=1}^s\mathcal O_A(a_j)$.
\end{lem}

\begin{proof}
By Proposition~\ref{p:secfg}, $E$ is finitely generated and embeds into a finite direct sum of shifts of $A$.
Thus right multiplication by $x$ is injective on $E$.
With $\sigma$ as in \eqref{e:ns-normalizing}, the exact sequences \eqref{e:ns-module-restriction} and \eqref{e:ns-object-restriction} hold.
As in \eqref{e:Ecoh}, we obtain an exact sequence
\begin{equation}\label{e:ns-lifting-cohomology}
H_A^i(\mathcal E_\sigma(-1))
\to H_A^i(\mathcal E)
\to H_B^i(\overline{\mathcal E})
\to H_A^{i+1}(\mathcal E_\sigma(-1))
\end{equation}
in $\GrMod A$ for every $i\geq0$.

We first show that $H_A^1(\mathcal E)=0$.
Since $\overline{\mathcal E}\cong\bigoplus_{j=1}^s\mathcal O_B(a_j)$,
we have $H_B^1(\overline{\mathcal E})=0$ by \eqref{e:stext}.
Taking $i=1$ in \eqref{e:ns-lifting-cohomology},
we obtain surjections $H_A^1(\mathcal E_\sigma(-1))_n \to H_A^1(\mathcal E)_n$
for every $n\in\mathbb Z$.
As in \eqref{e:Etwist}, we have
\begin{equation}\label{e:Hineq}
\dim_k H_A^1(\mathcal E)_n
\leq\dim_k H_A^1(\mathcal E_\sigma(-1))_n
=\dim_k H_A^1(\mathcal E)_{n-1}.
\end{equation}
Since $\dim_k H_A^1(\mathcal E)<\infty$, we have
$H_A^1(\mathcal E)_n=0$ for $n\ll0$.
Therefore, \eqref{e:Hineq} implies
$H_A^1(\mathcal E)=H_A^1(\mathcal E_\sigma(-1))=0$.

Since $H_B^0(\overline{\mathcal E})\cong\bigoplus_{j=1}^s B(a_j)$ as graded right $A$-modules and $H_A^1(\mathcal E_\sigma(-1))=0$, taking $i=0$ in \eqref{e:ns-lifting-cohomology} yields an exact sequence
\begin{equation}\label{e:normal}
0\to E_\sigma(-1)\xrightarrow{\,\cdot x\,}E
\to\bigoplus_{j=1}^s B(a_j)\to0
\end{equation}
in $\grmod A$. In particular, we see that 
$E/E x\cong\bigoplus_{j=1}^s B(a_j)$ in $\grmod B$.

Let $e_j$ denote the standard generator of the $j$th summand of $\bigoplus_{j=1}^s B(a_j)$.
Choose a homogeneous lift $\widetilde e_j\in E_{-a_j}$ of $e_j$ under the surjection
$E\to E/E x\cong\bigoplus_{j=1}^s B(a_j)$.
These lifts define a graded right $A$-module homomorphism
\[
f:\bigoplus_{j=1}^s A(a_j)\to E;
\quad
(c_1,\ldots,c_s)\mapsto\sum_{j=1}^s \widetilde e_jc_j.
\]
Since the images of $\widetilde e_1,\ldots,\widetilde e_s$ generate $E/E x$,
we have $E=\sum_{j=1}^s \widetilde e_jA+E x=\operatorname{Im}f+E x$.
Hence $E=\operatorname{Im}f+E A_{\geq 1}$.
Since $E$ is finitely generated, graded Nakayama's lemma implies $E=\operatorname{Im}f$.
Thus $f$ is surjective.
Using \eqref{e:normal} and $H_B(t)=(1-t)H_A(t)$, we have 
\[
(1-t)H_E(t)
=\sum_{j=1}^s t^{-a_j}H_B(t)
=(1-t)\sum_{j=1}^s t^{-a_j}H_A(t).
\]
Hence $E$ and $\bigoplus_{j=1}^s A(a_j)$ have the same Hilbert series, so $f$ is an isomorphism.
Applying $\pi_A$ proves the assertion.
\end{proof}

Combining the preceding two lemmas with
Theorem~\ref{t:char}, we obtain the following result.

\begin{thm}\label{t:ns-rankone}
Assume that $d\geq5$ and that $A$ admits a regular normal sequence $x_1,\ldots,x_{d-4}$ of degree one.
Let $\mathcal E\in\qgr A$ be rank-one torsion-free with
$\dim_k H_A^i(\mathcal E)<\infty$ for $1\leq i\leq d-2$.
Then $\Delta(\mathcal E)\geq0$.
Moreover, $\Delta(\mathcal E)=0$ if and only if $\mathcal E\cong\mathcal O_A(a)$ for some $a\in\mathbb Z$.
\end{thm}

\begin{proof}
Set $\mathcal E^{[0]}:=\mathcal E$. For $1\leq j\leq d-4$, set
\[
E^{[j-1]}:=\omega_{A^{[j-1]}}\mathcal E^{[j-1]} \quad\text{and}\quad
\mathcal E^{[j]}:=\pi_{A^{[j]}}(E^{[j-1]}/E^{[j-1]}x_j).
\]
By Proposition~\ref{p:ns-quot} and successive applications of Lemma~\ref{l:ns-res}, for every $0\leq j\leq d-4$, the object $\mathcal E^{[j]}$ is rank-one torsion-free and satisfies
\[
\Delta_{A^{[j]}}(\mathcal E^{[j]})=\Delta_A(\mathcal E)
\quad\text{and}\quad
\dim_k H_{A^{[j]}}^i(\mathcal E^{[j]})<\infty
\quad\text{for }1\leq i\leq d-j-2.
\]
Since $A^{[d-4]}$ has dimension four and
$\dim_k H_{A^{[d-4]}}^1(\mathcal E^{[d-4]})<\infty$,
it follows from Theorem~\ref{t:char} and
\eqref{e:ns-delta-four} that
\[
1-2\Delta_A(\mathcal E)
=1-2\Delta_{A^{[d-4]}}(\mathcal E^{[d-4]})
=\chi(\mathcal E^{[d-4]},\mathcal E^{[d-4]})\leq1.
\]
Hence $\Delta_A(\mathcal E)\geq0$.

If $\Delta_A(\mathcal E)=0$, then $\chi(\mathcal E^{[d-4]},\mathcal E^{[d-4]})=1$.
Theorem~\ref{t:char} therefore shows $\mathcal E^{[d-4]}\cong\mathcal O_{A^{[d-4]}}(a)$ for some $a\in\mathbb Z$.
Applying Lemma~\ref{l:ns-lift} successively for $j=d-4,\ldots,1$, we obtain $\mathcal E\cong\mathcal O_A(a)$.
The converse follows from the fact that $\Delta(\mathcal O_A(a))=0$.
\end{proof}

Using an Ext-vanishing condition analogous to $\eta$, we obtain the following intrinsic characterization of the objects $\mathcal O_A(a)$.

\begin{thm}\label{t:ns-main}
Assume that $d\geq5$ and that $A$ admits a regular normal
sequence $x_1,\ldots,x_{d-4}$ of degree one.
Let $\mathcal E\in\qgr A$.
Then $\mathcal E\cong\mathcal O_A(a)$ for some $a\in\mathbb Z$
if and only if the following conditions hold.
\begin{enumerate}[label=\textup{(\roman*)}]
\item $\mathcal E$ is rank-one torsion-free.
\item For every $\mathcal F\in\qgr A$ and $1\leq i\leq d-2$, we have
$\Ext_{\qgr A}^i(\kappa_A^n\mathcal F,\mathcal E)=0$ for $n\gg0$.
\item $\Delta(\mathcal E)=0$.
\end{enumerate}
\end{thm}

\begin{proof}
Suppose first that $\mathcal E\cong\mathcal O_A(a)$.
Since $A$ is a domain by Proposition~\ref{p:ns-quot},
$\mathcal E$ is rank-one torsion-free by Lemma~\ref{l:Obasic}.
Condition (ii) follows from \eqref{e:ns-serre}, and
$\Delta(\mathcal O_A(a))=\Delta(\mathcal O_A)=0$.

Conversely, suppose that $\mathcal E$ satisfies the stated conditions.
For $0\leq b\leq d-1$ and $1\leq i\leq d-2$, we have
\[
H_A^i(\mathcal E)_{-b-dn}
\cong \Ext_{\qgr A}^i(\kappa_A^n\mathcal O_A(b),\mathcal E)=0
\qquad\text{for }n\gg0
\]
by \eqref{e:kappaO} and (ii).
Taking a common bound for these finitely many pairs $(b,i)$, we obtain
$H_A^i(\mathcal E)_m=0$ for $1\leq i\leq d-2$ and $m\ll0$.
By Serre vanishing and Ext-finiteness, we have
$\dim_k H_A^i(\mathcal E)<\infty$ for $1\leq i\leq d-2$.
By Theorem~\ref{t:ns-rankone}, we conclude that
$\mathcal E\cong\mathcal O_A(a)$ for some $a\in\mathbb Z$.
\end{proof}

We now use Theorem~\ref{t:ns-main} to extend
Theorem~\ref{t:intrinsic-O}.

\begin{thm}\label{t:ns-intrinsic-O}
Let $A$ be a noetherian AS-regular algebra of dimension
$d\geq5$ with Hilbert series $H_A(t)=(1-t)^{-d}$,
and assume that $A$ admits a regular normal sequence
$x_1,\ldots,x_{d-4}$ of degree one.
Let $B$ be a noetherian AS-regular algebra.
For every equivalence $F:\qgr A\to\qgr B$,
there exists an integer $c$ such that
\[
F(\mathcal O_A(i))\cong\mathcal O_B(i+c)
\qquad\text{for every }i\in\mathbb Z.
\]
\end{thm}

\begin{proof}
By Lemma~\ref{l:dim-hilbert}, $B$ has dimension $d$
and Hilbert series $H_B(t)=(1-t)^{-d}$.
Let $G$ be a quasi-inverse of $F$. Fix $j\in\mathbb Z$ and set
$\mathcal E:=G(\mathcal O_B(j))$.

We show that $\mathcal E$ satisfies conditions (i)--(iii) of Theorem~\ref{t:ns-main}.
For every $\mathcal F\in\qgr A$ and $0\leq i\leq d-2$, we have
\begin{equation}\label{e:(ii)}
\Ext_{\qgr A}^i(\kappa_A^n\mathcal F,\mathcal E)
\cong
\Ext_{\qgr B}^i(\kappa_B^n F(\mathcal F),\mathcal O_B(j))
=0
\qquad\text{for }n\gg0
\end{equation}
by Lemma~\ref{l:intrinsic}(1) and \eqref{e:ns-serre}.
In particular, (ii) holds.
By Lemma~\ref{l:intrinsic}(2), $\rk_A\mathcal E=\rk_B\mathcal O_B(j)=1$.
By \eqref{e:kappaO} and \eqref{e:(ii)},
we have $H_A^i(\mathcal E)_m=0$ for $0\leq i\leq d-2$ and $m\ll0$.
Since $A$ is a domain by Proposition~\ref{p:ns-quot},
it follows from Lemma~\ref{l:ns-ref} that $\mathcal E$ is torsion-free.
This proves (i).
Finally, $\Delta_A(\mathcal E)=\Delta_B(\mathcal O_B(j))=0$ by Proposition~\ref{p:ns-delta}(2), so (iii) holds.

Thus Theorem~\ref{t:ns-main} gives a map $g:\mathbb Z\to\mathbb Z$ such that
$G(\mathcal O_B(j))\cong\mathcal O_A(g(j))$ for every $j\in\mathbb Z$.
Comparing dimensions of Hom spaces as in the proof of Theorem~\ref{t:intrinsic-O},
we obtain $g(j)=j+b$ for some $b\in\mathbb Z$.
Applying $F$, we obtain the desired isomorphism with $i=j+b$ and $c=-b$.
\end{proof}

With $F$ and $c$ as in Theorem~\ref{t:intrinsic-O}
or~\ref{t:ns-intrinsic-O}, we have
\[
\dim_k H_A^i(\mathcal M)_n
=\dim_k H_B^i(F(\mathcal M))_{n-c}
\]
for every $\mathcal M\in\qgr A$, $i\geq0$, and $n\in\mathbb Z$.
Indeed, the assertion is immediate if $\gldim A\leq1$.
When $\gldim A\geq 2$, it follows from Lemma~\ref{l:semilinear}(1) that
\[
\dim_k H_A^i(\mathcal M)_n
=\dim_k\Ext_{\qgr B}^i(\mathcal O_B(c-n),F(\mathcal M))
=\dim_k H_B^i(F(\mathcal M))_{n-c}.
\]

We now prove the main result of this section,
a rigidity theorem for higher-dimensional noncommutative projective spaces.

\begin{thm}\label{t:ns-rigidity}
Let $A$ be a noetherian AS-regular algebra of dimension
$d\geq5$ with Hilbert series $H_A(t)=(1-t)^{-d}$,
and assume that $A$ admits a regular normal sequence
$x_1,\ldots,x_{d-4}$ of degree one.
Let $B$ be a noetherian AS-regular algebra.
Then the following are equivalent.
\begin{enumerate}
\item $\GrMod A\simeq\GrMod B$.
\item $(\QGr A,\mathcal O_A)\simeq (\QGr B,\mathcal O_B)$.
\item $\QGr A\simeq\QGr B$.
\item $\qgr A\simeq\qgr B$.
\item $A$ is isomorphic to a Zhang twist of $B$ as a graded ring.
\end{enumerate}
These conditions remain equivalent when the equivalences in \textup{(1)--(4)} are $k$-linear and
the isomorphism in \textup{(5)} is an isomorphism of graded $k$-algebras.
\end{thm}

\begin{proof}
The implications $(1)\Rightarrow(2)\Rightarrow(3)$ follow from \eqref{e:GtQ}.
The implication $(3)\Rightarrow(4)$ follows by restricting to the full subcategories of noetherian objects.
By Theorem~\ref{t:ns-intrinsic-O} and Proposition~\ref{p:reconst}, we have $(4)\Rightarrow(5)$.
If (5) holds, then \cite[Theorem~3.1]{Zh} gives an equivalence $\GrMod A\simeq\GrMod B$.

The $k$-linear case follows in the same way.
\end{proof}

\begin{rem}\label{r:tw}
In Theorems~\ref{t:ns-rankone}--\ref{t:ns-rigidity},
it is enough to assume that the required regular normal
sequence exists in some Zhang twist of $A$.
Indeed, by \cite{Zh}, Zhang twisting induces a $k$-linear equivalence preserving each $\mathcal O(i)$ up to isomorphism, so the claim follows from Lemma~\ref{l:intrinsic} and Proposition~\ref{p:ns-delta}(2).
\end{rem}

We conclude with an application of the rigidity theorems to iterated Ore extensions.
A standard graded \emph{iterated Ore extension of automorphism type} over $k$ is a graded algebra of the form
\[
A=k[x_1][x_2;\sigma_2]\cdots[x_d;\sigma_d],
\]
where $\sigma_i \in \GrAut(k[x_1][x_2;\sigma_2]\cdots[x_{i-1};\sigma_{i-1}])$ for $2\leq i\leq d$, and $\deg x_i=1$ for $1\leq i\leq d$.

\begin{cor}\label{c:ore}
Let $A=k[x_1][x_2;\sigma_2]\cdots[x_d;\sigma_d]$ be a standard graded iterated Ore extension of automorphism type over $k$, and let $B$ be a noetherian AS-regular algebra.
Then the following are equivalent.
\begin{enumerate}
\item $\QGr A$ and $\QGr B$ are $k$-linearly equivalent.
\item $\GrMod A$ and $\GrMod B$ are $k$-linearly equivalent.
\item $B$ is isomorphic to a Zhang twist of $A$ as a graded $k$-algebra.
\end{enumerate}
\end{cor}

\begin{proof}
It is well known that $A$ is noetherian AS-regular of dimension $d$ with Hilbert series $H_A(t)=(1-t)^{-d}$.
For $d\geq5$, the elements $x_d,x_{d-1},\ldots,x_5$ form a regular normal sequence of degree one.
The assertion follows from Theorems~\ref{t:rigidity} and~\ref{t:ns-rigidity}, since Zhang twisting is symmetric;
see \cite[Proposition~2.5]{Zh}.
\end{proof}

\begin{rem}
For a graded algebra $A$, let $\check A$ denote the associated $\mathbb Z$-algebra, with components
$\check A_{ij}=A_{j-i}$ for $i,j\in\mathbb Z$
and matrix multiplication induced by the multiplication in $A$.
Under the hypotheses of Theorem~\ref{t:rigidity}
or~\ref{t:ns-rigidity}, we see that $\QGr A$ and $\QGr B$ are $k$-linearly equivalent if and only if
$\check A\cong\check B$ as $\mathbb Z$-algebras over $k$.
Indeed, this follows from the corresponding rigidity theorem
and \cite[Theorem~1.2]{Sie}.
\end{rem}

\section*{Acknowledgments}
The author was supported by JSPS KAKENHI Grant Number JP26K06761.

\section*{Use of AI}
In preparing this manuscript, the author used ChatGPT to help check mathematical arguments and refine the exposition.
The author takes full responsibility for the content of this paper.

\end{document}